\documentclass[12pt]{article}

\usepackage{amsfonts,amsmath,amsthm,nccmath,enumitem,setspace,graphicx,float}
\usepackage{amssymb}
\usepackage[dvipsnames]{xcolor}
\usepackage[hidelinks]{hyperref}
\usepackage[margin=2.5cm]{geometry}
\usepackage{subcaption}
\usepackage{thm-restate}
\usepackage{multicol}
\usepackage{dsfont}
\usepackage{bm}
\usepackage{caption}
\usepackage{mathrsfs}

\usepackage{tikz}

\usetikzlibrary{positioning,calc}

\usepackage[normalem]{ulem}

\newtheorem{theorem}{Theorem}[section]
\newtheorem{corollary}[theorem]{Corollary}
\newtheorem{lemma}[theorem]{Lemma}

\newtheorem{rem}[theorem]{Remark}

\theoremstyle{definition}
\newtheorem{definition}[theorem]{Definition}

\usepackage{tikz}
\tikzstyle{vertex}=[circle, draw=black, fill=black, minimum size=2pt, inner sep=2]
\usetikzlibrary{arrows, snakes,
arrows.meta,calc,decorations.markings,math,arrows.meta}

\newcommand{\lcm}{\textrm{lcm}}

\newcommand{\Z}{\mathbb{Z}}

\makeatletter

\tikzset{
  on each segment/.style={
    decorate,
    decoration={
      show path construction,
      moveto code={},
      lineto code={
        \path [#1]
        (\tikzinputsegmentfirst) -- (\tikzinputsegmentlast);
      },
      curveto code={
        \path [#1] (\tikzinputsegmentfirst)
        .. controls
        (\tikzinputsegmentsupporta) and (\tikzinputsegmentsupportb)
        ..
        (\tikzinputsegmentlast);
      },
      closepath code={
        \path [#1]
        (\tikzinputsegmentfirst) -- (\tikzinputsegmentlast);
      },
    },
  },
  mid arrow/.style={postaction={decorate,decoration={
        markings,
        mark=at position .5 with {\arrow[scale=1.2,#1]{stealth}}
      }}},
}

\usetikzlibrary{decorations.markings}
\tikzset{
    set arrow inside/.code={\pgfqkeys{/tikz/arrow inside}{#1}},
    set arrow inside={end/.initial=>, opt/.initial=},
    /pgf/decoration/Mark/.style={
        mark/.expanded=at position #1 with
        {
            \noexpand\arrow[\pgfkeysvalueof{/tikz/arrow inside/opt}]{\pgfkeysvalueof{/tikz/arrow inside/end}}
        }
    },
    arrow inside/.style 2 args={
        set arrow inside={#1},
        postaction={
            decorate,decoration={
                markings,Mark/.list={#2}
            }
        }
    },
}

\makeatother

\let\oldproofname=\proofname
\renewcommand{\proofname}{\rm\bf{\oldproofname}}

\usepackage{tikzsymbols}

\usepackage{tikzsymbols}

\title{Completing the solution of the uniform Oberwolfach problem for
the complete equipartite symmetric digraph}

\author{Alice Lacaze-Masmonteil\thanks{University of Auckland, Auckland, 1010, New Zealand. Email: alac472@UoA.auckland.ac.nz.}\;, 
Tommaso Traetta\thanks{Department of Civil, Environmental, Architectural Engineering and Mathematics, Università degli Studi di Brescia, Via Branze 43, 25123 Brescia, Italy. E-mail: tommaso.traetta@unibs.it}}

\date{}
\begin{document}

\maketitle

\begin{abstract}
We resolve the last outstanding case of the directed Oberwolfach problem for the complete  equipartite symmetric digraph $K^*_{n[m]}$ with $n$ parts of size $m$ and cycles of uniform length. We achieve this result by showing that, if $n, t\geq 5$, with $t$ odd, the digraph $K^*_{2n[t]}$ admits a decomposition into spanning subdigraphs whose components are directed $t$-cycles. This result is obtained by means of a variant of the cross product of graphs, which allows us to blow up 2-factorisations of the complete symmetric digraph $K^*_{2n}$ into the desired decomposition of $K^*_{2n[t]}$. The decompositions that cannot be obtained by this method are constructed using directed cycle frames, which are generalisations of resolvable holey Mendelsohn designs. 
\end{abstract}



\section{Introduction}
\label{S:intro}
 Given an undirected graph $\Gamma$, we denote its vertex set by $V(\Gamma)$ and its edge set by $E(\Gamma)$. As for a directed graph (digraph for short) $D$, we denote its arc set by $A(D)$. We say that a digraph $D$ is \emph{symmetric} when $(y,x)\in A(D)$ if $(x,y)\in A(D)$.

By $[g_1, \ldots, g_n]$, we denote the multiset of positive integers $g_1, \ldots, g_n$. We use the exponential notation and write
$[g_1^{e_1}, \ldots, g_n^{e_n}]$ to denote the multiset of integers containing exactly $e_i\geqslant 1$ copies of $g_i$, that is, each $g_i$ has multiplicity $e_i$.
Then, we denote by $K_{[g_1^{e_1}, \ldots, g_n^{e_n}]}$ the complete multipartite graph with $n$ independent sets (also called \emph{parts} or \emph{groups}) of size $g_1, \ldots, g_n$, respectively, with each size occurring $e_i \geqslant 1$ times.  When all groups are of size $m$, this gives rise to the \emph{complete equipartite graph}, denoted by $K_{n[m]}$. For $m=1$, we obtain the \emph{complete graph} $K_{n[1]}$ of order $n$, usually denoted by $K_n$.

When $n$ is even, we let $K_n-I$ denote the complete graph with the edges of a spanning $1$-regular graph I (i.e., a \emph{1-factor}) removed. A $2$-\emph{factor} $F$ of a graph $\Gamma$ is a $2$-regular spanning subgraph of $\Gamma$; we say that $F$ is of \emph{type $[t_1^{e_1}, t_2^{e_2}, \ldots, t_s^{e_s}]$} if the multiset of cycle lengths is  $[t_1^{e_1}, t_2^{e_2}, \ldots, t_s^{e_s}]$. We use exponential notation and write $t_i^r$ to indicate that $F$ has exactly $r$ cycles of length $t_i$.  A $2$-factor of $\Gamma$ type $[t^s]$ is a \emph{$C_t$-factor}, where $C_t$ denotes a cycle of length $t$ ($t$-cycle for short).

An \emph{$F$-decomposition} of  $\Gamma$ is a partition of the edge-set of $\Gamma$ into copies of a given graph $F$. When $F$ is a $2$-regular graph, we also speak of a \emph{$2$-decomposition}. Furthermore, if $F$ is a 2-factor of type $[t_1^{e_1}, t_2^{e_2}, \ldots, t_s^{e_s}]$, then an $F$-decomposition of $\Gamma$ is also known as a 
\emph{$2$-factorisation} or, more precisely, as a \emph{$[t_1^{e_1}, t_2^{e_2}, \ldots, t_s^{e_s}]$-factorisation of $\Gamma$}. A decomposition of $\Gamma$ into $C_t$-factors is a \emph{$C_t$-factorisation} of $\Gamma$. 

Given an undirected graph $\Gamma$, we denote by $\Gamma^*$ its \emph{directed symmetric counterpart}. Namely, this is the directed graph (digraph for short) obtained from $\Gamma$ by replacing each edge with a pair of arcs in opposite directions. Therefore,  $K^*_n$ and $K^*_{n[m]}$ denote the \emph{complete symmetric digraph} and
the \emph{complete symmetric equipartite digraph}, respectively. If $d$ is a positive even integer, then a digraph $\Gamma$ is \emph{$d$-regular} if each of its vertices have in-degree and out-degree equal to $\frac{d}{2}$.
 Therefore, a $2$-regular digraph is the vertex disjoint union of directed cycles; we denote a directed $t$-cycle by $\vec{C}_t$.
 A \emph{directed $2$-factor} of a digraph $\Gamma$ is a $2$-regular spanning subdigraph of $\Gamma$. All terminology pertaining to 
decompositions and factorisations defined in the preceding paragraphs can then be analogously defined for directed graphs. We note that a decomposition of $K_n^*$ into directed $t$-cycles is also known as a \emph{Mendelsohn design with blocks of size $t$}.

Introduced by Ringel \cite{Ringel} in 1967, the \emph{Oberwolfach problem} of order $n$, denoted OP$(t_1^{e_1},$ $\ldots, t_s^{e_s})$, asks whether $K_n$ (when $n$ is odd), or $K_n-I$ (when $n$ is even), admits a $[t_1^{e_1}, \ldots, t_s^{e_s}]$-factorisation when each $t_i\geqslant 3$ and $e_1t_1+e_2t_2+\cdots+e_st_s=n$. More generally, one could consider a natural generalization of the Oberwolfach problem to any (directed) graph $\Gamma$, denoted by OP$(\Gamma; t_1^{e_1}, \ldots, t_s^{e_s})$, which asks for a (directed) $[t_1^{e_1}, \ldots, t_s^{e_s}]$-factorisation of $\Gamma$. It will be always understood that $e_1t_1+\cdots+e_st_s = |V(\Gamma)|$, and each $t_i\geq 2$ if $\Gamma$ is a digraph or $t_i\geqslant 3$ when $\Gamma$ is a graph. The instance of the OP in which $[t_1^{e_1}, \ldots, t_s^{e_s}]=[t^{s}]$ is known as the \emph{uniform} Oberwolfach problem for $\Gamma$.
 
In this paper, we mainly deal with factorisations of $\Gamma$ into copies of $C_t$-factors or $\vec{C}_t$-factors. In the undirected case, the existence of a $C_t$-factorisation of $K_n$ or $K_n-I$ (that is, a solution to OP$(t^{\frac{n}{t}})$ was completely resolved in \cite{AlspachHaggkvist, ASSW, Hoff,  Ray-Wilson}. 

\begin{theorem} [\cite{AlspachHaggkvist, ASSW, Hoff, Ray-Wilson}]
\label{thm:und}
Let $s \geqslant 1$ and $t\geq 3$. Then $K_{n}$, if $n$ is odd, or $K_{n}-I$, if $n$ is even, admits a $C_t$-factorisation if and only if $n \equiv 0 \pmod{t}$ and $(n,t)\not\in \{(6,3), (12,3)\}$.
\end{theorem}

Although OP$(t_1^{e_1},$ $\ldots, t_s^{e_s})$ is still open,  Glock et al.\ \cite{GJKKO} have recently provided a non-constructive asymptotic solution to the Oberwolfach problem for every $n$ larger than a lower bound that is however unquantified.   In contrast to this non-constructive asymptotic result, some recent explicit constructions completely settle the cases of OP$(t_1^{e_1}, \ldots, t_s^{e_s})$ where some $t_i$ is sufficiently large and $e_i=1$ \cite{BuDaTr22, Traetta},  all the integers $m_i$ are even \cite{BryantDanziger},  or the order $n$ belongs to a particular infinite family of primes \cite{BryantSchar09} or is twice a prime \cite{AlBrHoMaSc16}. We direct the reader to a recent survey \cite{BDT-Survey} on constructive approaches and known solutions to the Oberwolfach problem and some of its variants.

In \cite{Liu}, Liu took a major step towards resolving OP$(K_{n[m]}; t^s)$ which is the uniform cycle length case for the complete equipartite version of the OP. Prior to the work of \cite{Liu}, Piotrowski \cite{Piotro} had completely resolved the Oberwolfach problem on the complete bipartite graph $K_{2[m]}$. In addition, Rees \cite{Rees} characterized pairs $(n,m)$ for which $K_{n[m]}$ admits a $C_3$-factorisation. Lastly, in a second paper \cite{Liu2}, Liu  addressed all outstanding cases of OP$(K_{n[m]}; t^s)$ thereby yielding the following complete solution to OP$(K_{n[m]}; t^s)$. 

\begin{theorem} [\cite{Liu, Liu2, Piotro, Rees}]
\label{thm:Liu}
Let $t\geqslant  3$ and $m, n \geqslant 2$. Then $K_{n[m]}$ admits a $C_t$-factorisation if and only if $mn \equiv 0 \pmod{t}$, $m(n-1)$ is even, $t$ is even when $n=2$, and $(m, n, t) \not\in \{(2,3,3), (6,3,3), (2,6,3), (6,2,6)\}$.
\end{theorem}

As for $F$-decompositions of $K_{n[m]}$, where $F$ is 2-factor of $K_{n[m]}$ with variable cycle lengths, Bahmanian and \v{S}ajna \cite{Bah} developed two methods that allowed them to use solutions of the Oberwolfach problem to construct several infinite families of solutions to OP($K_{n[m]}; t_1^{e_1}, \ldots, t_s^{e_s})$.

The Oberwolfach problem for digraphs has recently garnered attention.  For an undirected graph $\Gamma$,  we obtain a solution to OP$(\Gamma^*; t_1^{e_1}, \ldots, t_s^{e_s})$ by twice orienting any solution to  OP$(\Gamma; t_1^{e_1}, \ldots, t_s^{e_s})$. Thus, when $\Gamma^*=K^*_n$, the literature predominantly focuses on the case where  $n=e_1t_1+\cdots+e_st_s$ is even. If  $\Gamma=K^*_n$, we simply write  OP$^*(t_1^{e_1}, \ldots, t_s^{e_s})$ in place of OP$(K_n^*; t_1^{e_1}, \ldots, t_s^{e_s})$. When all cycles have the same length $t$, then the OP$^*(t^{n/t})$ is completely resolved by Theorem \ref{thm:und} when $n$ is odd, or Theorem \ref{thm:Uniform} below.

\begin{theorem}[\cite{Abel, AdaBry, BenZha, BerGerSot, BurFranSaj, BurSaj, Alice, Til}] \label{thm:Uniform}
Let $n$ be an even integer. Then $K^*_n$ admits a $\vec{C}_t$-factorisation if and only if $n \equiv 0 \pmod{t}$ and $(n,t) \notin \{(4,4),(6,6), (6,3)\}$.
\end{theorem}

When cycles are of different lengths,  OP$(K_n^*; t_1^{e_1}, \ldots, t_s^{e_s})$ has been resolved for the following instances: when $s=2$ \cite{DanielAlice, KadriSajna}, when $F$ is a bipartite 2-factor and $n \equiv2 \pmod{4}$ \cite{Bipartite}, 
and when $t_1^{e_1}\in\{4^1,5^1\}$, and $t_2^{e_2}=3^{e_2}$ with $e_2 \in \mathbb{N}$ \cite{ZhangDu}. Kadri and \v{S}ajna \cite{KadriSajna} also defined a recursive method which gives rise to several infinite families of solutions. Lastly, all instances of  OP$(K_n^*; t_1^{e_1}, \ldots, t_s^{e_s})$, with $n \leqslant 17$, have been resolved \cite{KadriSajna, Qui}. 

The focus of this paper is OP$(K^*_{n[m]}; t^s)$,  which was formally defined by Francetić and \v{S}ajna \cite{FranSaj}. The obvious necessary conditions stipulate that $mn\equiv 0 \pmod{t}$, and when $n=2$, that $t$ be even. The case $m=1$ is completely resolved by Theorem \ref{thm:Uniform}. Furthermore, when $m(n-1)$ is even, a solution can be obtained from Theorem \ref{thm:Liu}. Consequently, the main case of interest is $m\geqslant 3$ odd and $n\geq 2$ even. 

For directed cycles of length three, Ushio \cite{Ushio} completely settled OP$(K^*_{n[m]}; 3^s)$ when $n=3$. Then, Bennett et al.\ \cite{BenWei} resolved OP$(K^*_{n[m]}; 3^s)$, except when $n=6$ and $m$ is not divisible by a prime $p\leqslant 17$. Francetić and \v{Sajna} \cite{FranSaj} reduced the set of possible exceptions to $m$ not divisible by a prime less than or equal to 37. Wang et al.\ \cite{Wang} then provided a complete solution to OP$(K^*_{n[m]}, 3^s)$.

\begin{theorem} [\cite{BenWei, FranSaj, Ushio, Wang}]
\label{thm:triples}
The digraph $K^*_{n[m]}$ admits a $\vec{C}_3$-factorisation if and only if $n\geq 3$, $nm \equiv 0 \pmod{3}$, and $(m,n) \neq (1,6)$. 
\end{theorem}

Francetić and \v{S}ajna \cite{FranSaj} then formally introduced OP$(K^*_{n[m]}; t^s)$. In doing so, they took an important step towards completely resolving the uniform case.

\begin{theorem} [Francetić and \v{S}ajna \cite{FranSaj}]
\label{thm:FranSaj}
Let $m,n, t \geqslant 2$ and let $g=\gcd(n,t)$. Assume that at least one of the following conditions hold:
\begin{enumerate}
    \item $m(n-1)$ is even;
    \item $g \not \in \{1,3\}$;
    \item $g=1$ and $n \equiv 0 \pmod{4}$ or $n \equiv 0 \pmod{6}$;
    \item $g=3$, and if $n=6$, then $m \equiv 0 \pmod{p}$ where $p\leqslant 37$ is a prime.
\end{enumerate}
Then $K^*_{n[m]}$ admits a $\vec{C}_t$-factorisation if and only if $mn\equiv 0 \pmod{t}$ and $t$ is even when $n=2$.
\end{theorem}

Using several reduction steps, Francetić and \v{S}ajna also show that Theorem \ref{thm:FranSaj} leaves two open cases of OP$(K^*_{n[m]}; t^s)$ (where $s=\frac{mn}{t}$):

\begin{enumerate}
\item $(m,n,t)=(m,6,3)$ where $m$ is prime and $m \geqslant 41$;
\item $(m, n,t)=(t, 2p, t)$ where $p, t$ are primes with $p \geqslant 5$ and $t \geqslant 3$. 
\end{enumerate}

By Theorem \ref{thm:triples}, only the case $(m, n,t)=(t, 2p, t)$ with $p,t \geqslant 5$ primes remains unresolved. This last outstanding case is settled by Theorem~\ref{thm:mainours}, which covers a broader range of cases in order to demonstrate the full scope of the techniques developed in this paper. Namely, we cover all  pairs $(n, t)$ with $n, t \geqslant 5$ and $t$ odd.

\begin{restatable}{theorem}{mainours}
\label{thm:mainours}
Let $n,t \geqslant 5$ with $t$ being odd. The digraph $K^*_{2n[t]}$ admits a $\vec{C}_t$-factorisation.
\end{restatable}

Theorem \ref{thm:mainours}, in conjunction with Theorems \ref{thm:Uniform}, \ref{thm:Liu}, \ref{thm:triples} and \ref{thm:FranSaj}, characterizes all triples $(m,n ,t)$ for which $K^*_{n[m]}$ admits a $\vec{C}_t$-factorisations. In other words, we prove the following.

\begin{theorem}
\label{thm:main}
Let $m \geqslant 1$  and $t, n\geqslant 2$. The digraph $K^*_{n[m]}$ admits a $\vec{C}_t$-factorisation if and only if $nm \equiv 0 \pmod{t}$, $t$ is even when $n=2$, and $(m,n,t) \not\in \{(1,4,4), (1,6,3), (1,6,6)\}$. 
\end{theorem}

This paper is organised as follows. In Section  \ref{S:prod}, using a variant of the cross product of graphs, we present a method that allows us to blow up $2$-factorisations of $K^*_{2n}$ into solutions of OP$(K^*_{2n[t]}; t^{2n})$. This blow-up construction is then applied to the $2$-factorisations provided in Section \ref{S:sol}, thus leading to Theorem~\ref{thm:main:1/2} which settles the cases of Theorem~\ref{thm:mainours} corresponding to  sufficiently large values of $t$. Then, in Section~\ref{S:sol},
we deal with OP$^*(5^r, 3^{s})$, whenever $r\in\{1,2\}$ and $s\equiv r \pmod{2}$; after recalling that the case $r=1$ has been completely solved, we prove the analogous result for $r=2$.

In Section \ref{S:DCF}, we present a method for constructing $\vec{C}_t$-factorisations of $K^*_{2n[t]}$ based on directed cycle frames. This method is then applied in Theorem~\ref{thm:main:2/2} to settle the cases of Theorem  \ref{thm:mainours} corresponding to sufficiently large values of $n$. By combining Theorems~\ref{thm:main:1/2} and \ref{thm:main:2/2}, we conclude by proving in Section \ref{S:proof}  Theorem \ref{thm:mainours}.

\section{Blowing-up directed cycle decompositions of $K^*_{2n}$}
\label{S:prod}

The purpose of this section is to show that, to construct a $\vec{C}_t$-factorisation of $K^*_{2n[t]}$, it suffices to construct a decomposition of $K^*_{2n}$ into directed cycles of prescribed lengths that satisfies a particular set of properties. In Section \ref{S:sol}, we then establish the existence of these decompositions of $K^*_{2n}$. To this end, we will require a decomposition of the graph $K_t$ into a possibly empty set of hamiltonian cycles and a single circulant of degree four. 

Let $t \geqslant 5$ and $S\subseteq \{0,1,\ldots, \lfloor\frac{t-1}{2}\rfloor\}$. A \emph{circulant of order $t$ with connecting set $S$}, denoted 
$X(t, S)$, is the graph on vertex set $\mathbb{Z}_t$ and edge set $\{\{i,j\} \mid i-j \in S \ \textrm{or} \ j-i\in S\}$ with computation done modulo $t$. If $S'\subseteq \{0,1,\ldots, t-1\}$, then the \emph{directed circulant of order $t$ with connecting set $S'$}, denoted  
$\vec{X}(t, S')$,
is the digraph on vertex set $\mathbb{Z}_t$ with arc set $\{(i,j) \mid j-i \in S'\}$. If $S'$ is inverse closed, then $\vec{X}(\mathbb{Z}_t,S')$ is a symmetric digraph. In this paper, we break from convention by allowing $0 \in S'$. In this case, there exists a directed loop at every vertex.

The existence of a decomposition of $K_t$ into hamiltonian cycles and a circulant of degree four is established in the following lemma found in \cite[Lemma 13]{DanielAlice}. 

\begin{lemma} [\cite{DanielAlice}]
\label{lem:decomcir}
For each odd integer $t\geqslant 5$, the graph $K_t$ admits a decomposition into $\frac{t-5}{2}$ copies of $C_t$ and one copy of $X(t, \{1,2\})$.
\end{lemma}

Observe that a hamiltonian cycle of $K_t$ is also the circulant $X(t, \{1\})$ and thus, the decomposition of Lemma \ref{lem:decomcir} can also be viewed as a decomposition of $K_t$ into circulants.

We denote by $H_t=\vec{X}(t, \Z_t)$ the \emph{reflexive complete symmetric digraph} on $t$ vertices. Namely, $H_t$ is the complete symmetric digraph of order $t$ with a directed loop added at every vertex. Next, we use Lemma \ref{lem:decomcir} to obtain a decomposition into circulants of $H_t$.

\begin{corollary}
\label{cor:decompcir}
For each odd integer $t\geqslant 5$, the digraph $H_t$ admits a decomposition into $\frac{t-5}{2}$ copies of $\vec{X}(t, \{\pm 1\})$ and one copy of $\vec{X}(t, \{0, \pm 1, \pm2\})$.
\end{corollary}

To use the decompositions of Corollary \ref{cor:decompcir} in the proof of Theorem \ref{thm:key}, we will require the following graph product. The \emph{cross product}, also known as the tensor product or the categorical product, of digraphs $G$ and $H$ is the digraph $G \times H$ on vertex set $V(G) \times V(H)$ in which there exists an arc $((g_1,h_1), (g_2,h_2))$ if and only if $(g_1, g_2) \in A(G)$ and $(h_1, h_2)\in A(H)$. 

The main result of this section is Theorem \ref{thm:key}. A key step in  
its proof requires a decomposition of $K^*_{2n[t]}$ into spanning subdigraphs that are cross-products of directed circulants of order $t$ with the digraph $K^*_{2n}$. 
These directed circulants are precisely those that appear in the decomposition of $H_t$ given in Corollary \ref{cor:decompcir}.

To construct a $\vec{C}_t$-factorisation of $K^*_{2n[t]}$,  we will also require decompositions of $K^*_{2n}$ into directed cycles whose lengths have a least common multiple less than or equal to $t$. To weaken this condition, we require our decompositions of $K^*_{2n}$ to satisfy further conditions, leading to the following definition. Here,  for the sake of brevity, a decomposition $\mathcal{D}$ of $K^*_{2n}$ into $2$-regular digraphs is briefly referred to as a \emph{$2$-decomposition}. We point out that the 2-regular digraphs in a 2-decomposition will not always be spanning subdigraph of $K^*_{2n}$. Lastly, by $\mathcal{C}_\mathcal{D}$, we denote the set of directed cycles that of all subdigraphs in $\mathcal{D}$. Clearly, $\mathcal{C}_\mathcal{D}$ is also a $2$-decomposition into directed cycles and can thus be viewed as refinement of $\mathcal{D}$.

Given a set of positive integers $L=\{\ell_1, \ldots, \ell_s\}$ and a set of directed cycles $\mathcal{C}$, the set $\mathcal{C}$ is said to \emph{span $L$} if each positive integer in $L$ occurs at least once as a cycle length of a directed cycle in $\mathcal{C}$ and the length of each directed cycle is in $L$.

\begin{definition}
\label{def:sym} 
Let $\mathcal{D}$ be a $2$-decomposition of $\Gamma$ such that 
$\mathcal{C}_\mathcal{D}$ spans  $L=\{\ell_1, \ldots, \ell_s\}$. Furthermore, let $\mathcal{L}=[L_1, \ldots, L_u]$ be a non-empty multiset of non-empty subsets of $L$ such that $L=\cup_{i=1}^u L_i$. We say that $\mathcal{D}$ is \emph{symmetric relative to $\mathcal{L}$} if $\mathcal{C}_\mathcal{D}$ admits a partition  $Q=\{Q_1, \ldots, Q_u\}$ such that each $Q_i$ is a decomposition of a symmetric subdigraph of $\Gamma$, which we denote by $\Gamma_i$, into directed cycles whose lengths belong to $L_i$. 
\end{definition}

In Section \ref{S:sol}, we construct a directed 2-factorization of $K^*_{2n}$ into directed 2-factors comprised of cycles of length 3 and 5. This 2-factorization can in fact be viewed as a decomposition of $K^*_{2n}$ into directed cycles of length 3 and 5, which in this case,  corresponds to the set $\mathcal{C}_{\mathcal{D}}$ from Definition \ref{def:sym}. From the definition of a directed 2-factorization, it follows that this set can then be partitioned into sets of cycles that form a directed 2-factor. However, we will show that a different partition, namely $Q$, can be used to construct a $\vec{C}_t$-factorization of $K^*_{2n[t]}$ under certain assumptions on $t$.

To describe these assumptions, we will require the following notation.  The  the multiset $\mathcal{L}$ of cycle lengths and the partition $Q$ given in Definition \ref{def:sym} will be strategically chosen so as to minimize $\max(\lcm(L_1), \ldots, \lcm(L_u))\leq \lcm(L)$. To simplify notation, we will write $\lcm(\mathcal{L})=\max(\lcm(L_1), \ldots, \lcm(L_u))$. Since $L=\cup_{i=1}^u L_i$, 
whenever  $\mathcal{D}$ is symmetric relative to $\mathcal{L}$, we must have
\begin{equation}\label{eq:L}
\max (L)\leq \lcm(\mathcal{L})\leq \lcm(L).
\end{equation}
We will apply Theorem \ref{thm:key} to the two extreme
cases where equality holds in \eqref{eq:L}, as described by 
Theorem \ref{thm:main:1/2}
where we take $\mathcal{L}=[L=\{3,5\}]$, in which case
$\lcm(\mathcal{L})= \lcm(L)=15$, 
and then we take $\mathcal{L}=[\{3\},\{5\}]$ and $L=\{3,5\}$, 
in which case we have
$\max (L)= \lcm(\mathcal{L})=5$.

We now prove the main result of this section, noting that it relies on Theorems~\ref{thm:cir1} and~\ref{prop:circ}, which are proved in Subsections~\ref{SS:cross} and~\ref{SS:spec}, respectively.

\begin{theorem}
\label{thm:key}
Let $L=\{\ell_1, \ldots, \ell_s\}$ be a set of odd integers greater than one and let $\mathcal{L}=[L_1, \ldots, L_u]$ be a non-empty multi-set of subsets of $L$. If $K^*_{2n}$ has a $2$-decomposition $\mathcal{F}=\{F_1, \ldots, F_d\}$ symmetric relative to $\mathcal{L}$, then for all odd $t\geqslant \max\{5, \lcm(\mathcal{L})\}$, the digraph $K^*_{2n[t]}$, on vertex set $V(K^*_{2n})\times \Z_t$, admits a $2$-decomposition $\mathcal{F}'=\{F_{ij}\mid 1\leq i\leq d, 1\leq j\leq t\}$ whose members satisfy the following properties:
\begin{enumerate}
    \item\label{thm:key:1} $V(F_{ij})= V(F_i)\times \Z_t$, and
    \item\label{thm:key:2} each $F_{ij}$ is the vertex-disjoint union of directed $t$-cycles.
\end{enumerate}
\end{theorem}
\begin{proof}
Observe that $K^*_{2n[t]}=K^*_{2n} \times H_t$. By Corollary \ref{cor:decompcir}, we have the following decomposition of $K^*_{2n[t]}$ into spanning digraphs:

\begin{align*}
H_t \times K^*_{2n}&
=(\vec{X}(t, \{0,\pm 1, \pm2\}) 
\oplus 
\vec{X}(t, \{\pm 1\})
\oplus \cdots \oplus 
\vec{X}(t, \{\pm 1\}))\times K^*_{2n}\\
&=(\vec{X}(t, \{0, \pm 1, \pm 2\})\times K^*_{2n})\oplus (\vec{X}(t, \{ \pm 1\})\times K^*_{2n}) \oplus \cdots \oplus  (\vec{X}(t, \{ \pm 1\})\times K^*_{2n}).
\end{align*} 
It is then enough to decompose 
$\Theta_1=\vec{X}(t, \{ \pm 1\})\times K^*_{2n}$
and 
$\Theta_2=\vec{X}(t, \{0, \pm 1, \pm 2\})\times K^*_{2n}$  into directed $2$-regular digraphs satisfying statements \ref{thm:key:1} and \ref{thm:key:2}. 
The result for $\Theta_1$ follows by applying  
Theorem \ref{thm:cir1}  with $\Gamma=K^*_{2n}$ and $\Omega=\vec{X}(t, \{ \pm 1\})$, and considering that $\Omega$ clearly has a $\vec{C}_t$-factorisation.
The result for $\Theta_2$ follows by applying Theorem \ref{prop:circ} and, for each $F_i\in\mathcal{F}$ and $1\leq a\leq 5$, taking the union of the digraphs $F_{ja}$ over all directed cycles $C_j$ of $F_i$.
\end{proof}

Observe that, if $\mathcal{F}$ in the statement is indeed a $2$-factorization, then the resulting $\vec{C}_t$-decomposition is also a $\vec{C}_t$-factorization of $K^*_{2n[t]}$.

\subsection{A variant of the cross product of graphs}
\label{SS:cross}

In this subsection, we prove Theorem \ref{thm:cir1} which will allow us to 
construct $\vec{C}_t$-factorisations of the cross product $\Gamma \times\Omega$ of two symmetric digraphs, whenever one has a $2$-decomposition and the other a $\vec{C}_t$-factorisation, both satisfying suitable further conditions. To obtain the desired construction, we will introduce a variant of the cross product of two digraphs. To define this variant, we will rely on arc labellings  with labels in $\{-1, 1\}$ to assign a new orientation to the arcs of the original cross product.

Let $\Gamma$ and $\Omega$ be two digraphs, and consider an arc-labelling function
$\beta:A(\Omega)\rightarrow\{-1,1\}$.  We define a graph related to $\Gamma\times \Omega$, which we denote as $\Gamma \times_\beta \Omega$. Its vertex set is

\[
V(\Gamma\times \Omega)=V(\Gamma)\times V(\Omega),
\]
and $\big((i,x),(j,y)\big)$ is an arc of $\Gamma\times_{\beta} \Omega$ if and only if $(x,y)\in A(\Omega)$ and either

\begin{enumerate}
\item $\beta(x,y)=1$ and $(i,j)\in A(\Gamma)$, or
\item $\beta(x,y)=-1$ and $(j,i)\in A(\Gamma)$.
\end{enumerate}

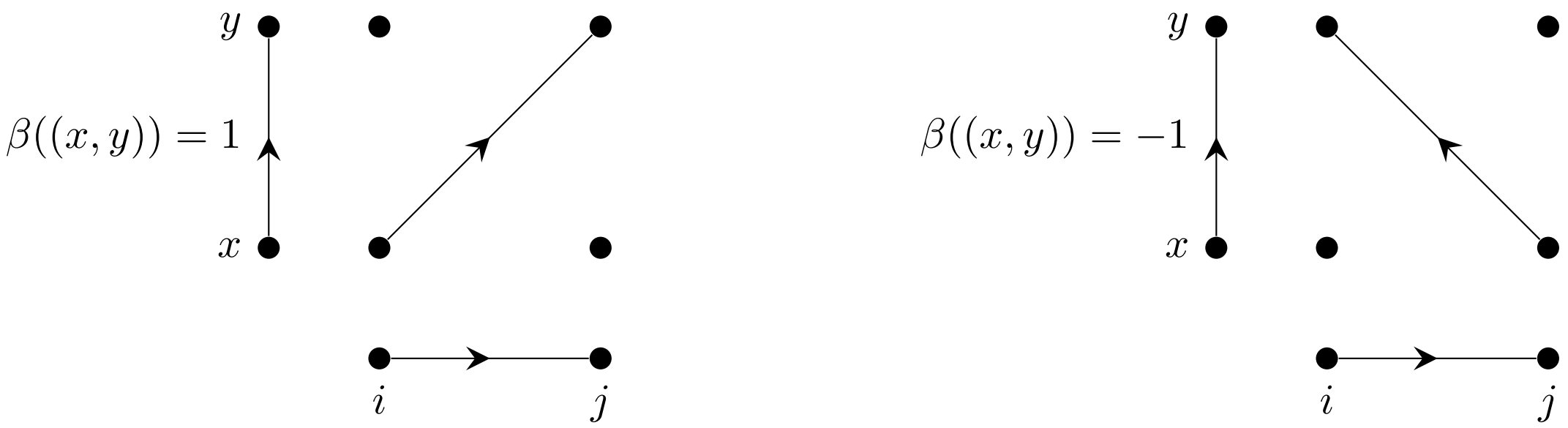
\noindent Figure \ref{fig:beta-cross-product} illustrates the product 
$\times_\beta$ of two arcs, for the two possible values of $\beta$.

\begin{figure}[htbp!]
\centering
\begin{subfigure}{0.49 \textwidth}
\begin{tikzpicture}[
>={Stealth[length=2mm,width=4mm]},
    every node/.style={font=\small},
    vertex/.style={circle,fill=black,inner sep=2pt}
]


\node[vertex] (x1) at (1,0) {};
\node[vertex] (y1) at (1,2) {};

\path [draw=black, postaction={very thick, on each segment={mid arrow}}]
(x1) to (y1);

\node[left=1mm] at (x1) {$x$};
\node[left=1mm] at (y1) {$y$};

\node[right=1mm of $(x1)!0.7!(y1)$] {};
\node[left=1mm of $(x1)!0.5!(y1)$] {$\beta((x,y))=1$};

\node[vertex] (i1) at (2,-1) {};
\node[vertex] (j1) at (4,-1) {};

\path [draw=black, postaction={very thick, on each segment={mid arrow}}]
(i1) to (j1);

\node[below=1mm] at (i1) {$i$};
\node[below=1mm] at (j1) {$j$};

\node[vertex] (p1a) at (2,0) {};
\node[vertex] (p1b) at (4,2) {};
\node[vertex] (p2b) at (2,2) {};
\node[vertex] (p2a) at (4,0) {};

\path [draw=black, postaction={very thick, on each segment={mid arrow}}]
(p1a) to (p1b);

\end{tikzpicture}
\caption{Arc of $\Gamma \times_{\beta} \Omega$ with $\beta((x,y))=1$.}
\end{subfigure}
\begin{subfigure}{0.49 \textwidth}
    \begin{tikzpicture}[
>={Stealth[length=2mm,width=4mm]},
    every node/.style={font=\small},
    vertex/.style={circle,fill=black,inner sep=2pt}
]


\node[vertex] (x2) at (9,0) {};
\node[vertex] (y2) at (9,2) {};

\path [draw=black, postaction={very thick, on each segment={mid arrow}}]
(x2) to (y2);

\node[left=1mm] at (x2) {$x$};
\node[left=1mm] at (y2) {$y$};

\node[left=1mm of $(x2)!0.5!(y2)$] {$\beta((x,y))=-1$};

\node[vertex] (i2) at (10,-1) {};
\node[vertex] (j2) at (12,-1) {};

\path [draw=black, postaction={very thick, on each segment={mid arrow}}]
(i2) to (j2);

\node[below=1mm] at (i2) {$i$};
\node[below=1mm] at (j2) {$j$};

\node[vertex] (p2a) at (10,0) {};
\node[vertex] (p2b) at (12,2) {};
\node[vertex] (p3a) at (10,2) {};
\node[vertex] (p3b) at (12,0) {};

\path [draw=black, postaction={very thick, on each segment={mid arrow}}]
(p3b) to (p3a);
\end{tikzpicture}
\caption{Arc of $\Gamma \times_{\beta} \Omega$ with $\beta((x,y))=-1$.}
\end{subfigure}
\caption{Illustrating the effect of the arc labelling of $\Omega$ on the orientation of the arcs of $\Gamma \times_{\beta} \Omega$.}
\label{fig:beta-cross-product}
\end{figure}

Additionally, given any subgraph $S$ of $\Omega$, we will often write  $\Gamma\times_\beta S$ in place of $\Gamma\times_{\beta_S} S$, where $\beta_S$ is the restriction of $\beta$ to the arc-set of $S$.

Next, we show how to construct $\times_\beta$ from the classical cross product. 
For $i\in\{1,-1\}$, let $\Omega_\beta^i$ denote the spanning subgraph of the digraph $\Omega$ whose arc set consists of all edges $(x,y)$ such that $\beta(x,y)=i$. 
Also, let $rev(\Omega)$ be the digraph obtained by reversing all arcs in $\Omega$, that is, $(x,y)\in A(\Omega)$ if and only if $(y,x)\in A(rev(\Omega))$. It is not difficult to check (see Figure \ref{fig:beta-cross-product}) that

\begin{equation}
  \label{xbeta_vs_x}
  \Gamma \times_\beta \Omega = (\Gamma \times \Omega_{\beta}^1) \oplus (rev(\Gamma) \times \Omega_{\beta}^{-1}). 
\end{equation}

The following properties of the product $\times_\beta$ are straightforward, and therefore we omit their proofs.

\begin{theorem}\label{thm:properties}
  Let $\Gamma$ and $\Omega$ be digraphs and let
  $\beta : A(\Omega)\rightarrow \{-1,1\}$.
  \begin{enumerate} 
    \item If   
    $\Gamma = \bigoplus_{i=1}^{\gamma} F_i$ and
    $\Omega = \bigoplus_{j=1}^{\omega} H_j$, then
    $\Gamma \times_\beta \Omega =
    \bigoplus_{i,j}\; 
    F_i \times_{\beta} H_j$;
    \item If   
    $\Gamma = \bigsqcup_{i=1}^{\gamma} F_i$ and
    $\Omega = \bigsqcup_{j=1}^{\omega} H_j$, then
    $
  \Gamma \times_\beta \Omega =
    \bigsqcup_{i,j}\; 
    F_i \times_{\beta} H_j;
    $
  \item If $\Gamma$ is a symmetric digraph, 
  then $\Gamma \times_\beta \Omega = \Gamma \times \Omega$;
  \item If $\Gamma$ is $2d_1$-regular and $\Omega$ is $2d_2$-regular, then 
  $\Gamma \times_\beta \Omega$ is  $2d_1d_2$-regular.
  \end{enumerate}
\end{theorem}

The fourth statement of Theorem \ref{thm:properties} implies that the product $\times_\beta$ of two $2$-regular digraphs, say $F$ and $H$, is also $2$-regular. Furthermore, the second statement of  Theorem~\ref{thm:properties} implies that
$F\times_\beta H$ is the vertex-disjoint union of
$A\times_{\beta_C} C$, 
for every directed cycle $A$ of $F$ and 
every directed cycle $C$ of $H$. Equivalently, 
denoting by $\mathcal{C}_F$ and 
$\mathcal{C}_H$ the set of directed cycles composing $F$ and $H$, respectively, we have that
\[
\textstyle  F\times_\beta H = 
\bigsqcup_{A\in \mathcal{C}_F,\, C\in \mathcal{C}_H}
A\times_\beta C.
\]

In the following, we introduce a condition on the binary map $\beta$ that will later be shown to ensure that the $2$-regular digraph
$\vec C_g\times_\beta \vec C_\ell$ is
uniform with cycles of the same length $\ell$.
(see Lemma \ref{lemma:CxC}).

First, given any subgraph $S$ of a digraph $\Omega$, we denote by $\sigma_\beta(S)=\sum_{e\in A(S)}\beta(e)$the sum of the values of $\beta$ over the arcs of $S$.

\begin{definition}
Let $H$ be a $2$-regular subgraph of a digraph $\Omega$ and let $L=\{\ell_1, \ldots, \ell_s\}$ be a  set of positive integers greater than one. 
A binary function 
$\beta:A(\Omega)\rightarrow \{-1,1\}$ is said to be
\emph{$L$-stable over $H$} if
\[ 
\sigma_\beta(C)\equiv 0 \pmod{lcm(L)}\;\;
\text{for every cycle $C$ of $H$}.
\]
We simply speak of an $L$-stable map whenever $\Omega$ is a $2$-regular digraph and $H=\Omega$.
\end{definition}

\begin{rem} \label{rem}
It follows that $\beta$ is $L$-stable over $H$ if and only if $\beta$ is $\{\ell\}$-stable over $H$ for every $\ell\in L$.
\end{rem}

The following lemma provides a necessary and sufficient condition for a digraph $\Omega$ to have an $L$-stable map over a given $2$-regular subgraph.

\begin{lemma} \label{stability_conditions}
Let $H$ be a $2$-regular subgraph of a digraph $\Omega$. Then, $\Omega$ admits an $L$-stable map over $H$ if and only if 
whenever $H$ has a cycle of odd length $\ell$, then
$lcm(L)$ is odd and $\ell\geq lcm(L)$.
\end{lemma}
\begin{proof} Assume that $\Omega$ admits an $L$-stable map 
$\beta:A(\Omega)\rightarrow \{-1,1\}$ over $H$.
Letting $C$ be a cycle of $H$ of odd length $\ell$, we have to show that $lcm(L)$ is odd and $\ell\geq lcm(L)$. 
Let $a$ be the number of edges of $C$ mapped by $\beta$ to $1$, 
and notice that $\sigma_\beta(C) = a-(\ell-a) = 2a-\ell=q \cdot lcm(L)$, for some $q\in\Z$. Since $\ell$ is odd, we must have that $q\neq0$ and $lcm(L)$ is odd. Considering that $\ell \geq |2a-\ell| = |q|lcm(L)$, it follows that
$\ell\geq lcm(L)$. 

Conversely, assume that $H$ is a $2$-regular subgraph of $\Omega$ satisfying the assumptions. We start by defining a map
$\beta:A(\Omega)\rightarrow \{-1,1\}$ by taking $\beta(x,y)=1$, for every arc $(x,y)$ belonging to $\Omega\setminus H$. Furthermore,
\begin{enumerate} 
\item on every cycle $C$ of $H$ of even length, $\beta$ is taken to map half of the arcs of $C$ to $1$, and the remaining arcs to $-1$;
\item on every cycle $C$ of $H$ of odd length $\ell\geq lcm(L)$, since $lcm(L)$ is odd by assumption, we can take $\beta$ to map $\frac{\ell-lcm(L)}{2}$ arcs of $C$ to $1$, and the remaining $\frac{\ell+lcm(L)}{2}$ arcs to $-1$.
\end{enumerate} 
With this choice of $\beta$, when $C$ has even length, then $\sigma_\beta(C)=0$; when $C$ has odd length $\ell$, then
$\sigma_\beta(C) = \frac{\ell-lcm(L)}{2}-\frac{\ell+lcm(L)}{2}=-lcm(L)$, thus showing that $\beta$ is $L$-stable over $H$.
\end{proof}

We now show that the $2$-regular digraph $\vec C_g\times_\beta \vec C_\ell$ is
uniform with cycles of length $\ell$ if and only if  $\beta$ is $\{g\}$-stable.

\begin{lemma}\label{lemma:CxC}
Let $g,\ell \geq 2$.
A map $\beta:A(\vec C_\ell)\rightarrow\{-1,1\}$ is $\{g\}$-stable if and only if
$\vec C_g\times_\beta \vec C_\ell$ is a $\vec C_\ell$-factor.
\end{lemma}
\begin{proof}
Let $\vec C_g=(0,1,\ldots,g-1)$, with vertices in $\mathbb Z_g$, and let
$\vec C_\ell=(x_0,x_1,\ldots,x_{\ell-1})$.
For every $k=1,\ldots,\ell-1$, let $X_k$ be the directed path of
$\vec C_\ell$ from $x_0$ to $x_k$, and set $X_\ell=\vec C_\ell$.

Assume first that $\beta$ is $\{g\}$-stable:
$\sigma_\beta(\vec C_\ell)\equiv 0 \pmod g$.
For every $i\in \mathbb Z_g$, consider the directed walk
\[
T_i=\big(
(i,x_0),
(i+\sigma_\beta(X_1),x_1),
\ldots,
(i+\sigma_\beta(X_k),x_k),
\ldots,
(i+\sigma_\beta(X_{\ell-1}),x_{\ell-1}),
(i+\sigma_\beta(X_\ell),x_0)
\big),
\]
where the first coordinates are taken modulo $g$.
Since $\sigma_\beta(X_\ell)=0$ in $\mathbb Z_g$, the last vertex of $T_i$ is
$(i,x_0)$. Moreover, for each $k=1,\ldots,\ell$, the arc from
\[
(i+\sigma_\beta(X_{k-1}),x_{k-1})
\quad\text{to}\quad
(i+\sigma_\beta(X_k),x_k)
\]
belongs to $\Gamma:=\vec C_g\times_\beta \vec C_\ell$, where indices on the
$x$'s are taken modulo $\ell$. Since
$x_0,x_1,\ldots,x_{\ell-1}$ are pairwise distinct, each $T_i$ is a directed
$\ell$-cycle of $\Gamma$.
Furthermore, the cycles $T_0,T_1,\ldots,T_{g-1}$ are pairwise vertex-disjoint (since they
contain distinct vertices with the same second coordinate $x_j$). Since these $g$ cycles have length $\ell$ and
$|V(\Gamma)|=g\ell$,
they cover all vertices of $\Gamma$. Hence
$\Gamma$ decomposes into $g$ vertex-disjoint copies of $\vec C_\ell$, and so
$\vec C_g\times_\beta \vec C_\ell$ is a $\vec C_\ell$-factor.

Conversely, assume that
$\Gamma=\vec C_g\times_\beta \vec C_\ell$
is a $\vec C_\ell$-factor. Let $W$ be the component of $\Gamma$ containing
$(0,x_0)$. Since $W$ is a directed cycle of length $\ell$, we may write
\[
W=
\big(
(i_0=0,x_0),
(i_1,x_1),
\ldots,
(i_{\ell-1},x_{\ell-1}),
(i_\ell=0,x_0)
\big).
\]
For each $j=1,\ldots,\ell$, the arc
$\big((i_{j-1},x_{j-1}),(i_j,x_j)\big)$
belongs to $\Gamma$, where indices on the $x$'s are taken modulo $\ell$.
By the definition of the product $\times_\beta$, 
we have that $(x_{j-1,} x_{j})\in A(\vec{C}_\ell)$ and 
\begin{enumerate}
\item 
$\beta(x_{j-1},x_{j})=1$, and 
$(i_{j-1},i_{j})\in A(\vec{C}_g)$, 
that is, $i_{j} = i_{j-1}+1$, or
\item $\beta(x_{j-1},x_{j})=-1$, and 
$(i_{j},i_{j-1})\in A(\vec{C}_g)$,
that is, $i_{j} = i_{j-1}-1$. 
\end{enumerate}
In other words,
$i_j=i_{j-1}+\beta(x_{j-1},x_j)$
in $\mathbb Z_g$. Therefore, by induction,
$i_j=\sigma_\beta(X_j)$
for every $j=1,\ldots,\ell$. In particular,
\[
0=i_\ell=\sigma_\beta(X_\ell)=\sigma_\beta(\vec C_\ell)
\]
in $\mathbb Z_g$, 
so $\beta$ is $\{g\}$-stable.
\end{proof}

It is not difficult to check that both conditions in Lemma \ref{lemma:CxC} are equivalent to requiring that 
$\vec C_g\times_\beta \vec C_\ell$ contains at least one directed $\ell$-cycle. 

Given two $2$-regular digraphs, say $F$ and $H$, we are now able to show how an $L$-stable map over $H$ influences the cycle-structure of 
$F \times _\beta H$.

\begin{theorem}\label{thm:2-regular}
Let $F$ be a directed $2$-regular graph of order $v$ whose cycle-lengths span the set $L$. Also, let $H$ be  a directed $2$-regular 
with cycle structure $[{m_1}, \ldots, {m_s}]$. 
If $H$ admits an $L$-stable map $\beta$, then
$F\times_\beta H$ is a $2$-regular digraph with cycle structure
$[m_1^v, \ldots, m_s^v]$
\end{theorem}
\begin{proof} Letting $A_1, \ldots, A_r$ denote the cycles of $F$, and $C_j$ denote the cycle of $H$ of length $m_j$, for every $j\in [1,s]$, 
by Theorem \ref{thm:properties}, we have that
\[\textstyle
F\times_\beta H = 
\bigsqcup_{i,j}\; A_i\times_\beta C_j.\]
Therefore, to prove that $F\times_\beta H$ is a $2$-regular digraph with cycle-structure $[m_1^v, \ldots, m_s^v]$, it is enough to show
that each $A_i\times_\beta C_j$ is a $\vec{C}_{m_j}$-factor. 
Since $\beta$ is $L$-stable, by Remark \ref{rem}, we have that 
$\beta$ is $\{\ell_i\}$-stable, where $\ell_i$ denotes the length of 
$A_i$. Then, Lemma \ref{lemma:CxC} guarantees that 
$A_i\times_\beta C_j$ is a $\vec{C}_{m_j}$-factor, thus proving the assertion.
\end{proof}

\begin{theorem} 
\label{thm:cir1}
Let $L=\{\ell_1, \ldots, \ell_s\}$ be a set of odd integers greater than one,  $\mathcal{L}=[L_1, \ldots, L_u]$ be a non-empty multi-set of subsets of $L$, and $\Gamma$ and $\Omega$ be symmetric digraphs. Assume that $\Gamma$ admits a $2$-decomposition $\mathcal{D}=\{F_1, \ldots, F_\gamma\}$ symmetric relative to $\mathcal{L}$ in which every directed cycle in each $F_i$ has odd length in $L$. If $\Omega$ admits a $\vec{C_t}$-factorisation  $\mathcal{H}$ for some odd $t\geq \lcm(\mathcal{L})$, then $\Gamma \times \Omega$ admits a $2$-decomposition $\mathcal{G}=\{G_{ij}\mid 1\leq i\leq \gamma, 1\leq j\leq |\mathcal{H}|\}$ whose members satisfy the following properties:
\begin{enumerate}
    \item \label{thm:cir1:1}$V(G_{ij})= V(F_i)\times V(\Omega)$, and
    \item \label{thm:cir1:2}each $G_{ij}$ is the vertex-disjoint union of directed $t$-cycles.
\end{enumerate}
\end{theorem}
\begin{proof}
Let $\mathcal{H}=\{H_1, \ldots, H_\omega\}$ be a $\vec{C_{t}}$-factorisation of  $\Omega$. 
Also, let $\mathcal{D}=\{F_1, \ldots, F_{\gamma}\}$ be a 
symmetric $2$-decomposition
of $\Gamma$ 
relative to $\mathcal{L}=\{L_1, \ldots, L_u\}$, and denote by $\mathcal{C}_\mathcal{D}$ the set of all directed cycles composing each $F_k$. By Definition \ref{def:sym}, we see that
\begin{itemize}
 \item $L=\bigcup_{k=1}^u L_k$ is the set of the lengths of the directed cycles 
that make up each $F_k$, and
 \item $\mathcal{C}_\mathcal{D}$ admits a partition  $\{\mathcal{C}_1, \mathcal{C}_2, \ldots, \mathcal{C}_u\}$ such that each $\mathcal{C}_k$ is a decomposition of a symmetric subdigraph of $\Gamma$ into directed cycles whose lengths belong to $L_k$. 
\end{itemize}

For $1\leq i\leq \gamma$ and $1\leq k\leq u$, we denote by $F_{ik}$ the possibly empty subdigraph of $F_i$ containing exactly the directed cycles belonging to $\mathcal{C}_k$; it follows that the $2$-decomposition $\mathcal{D}_k=\{F_{1k}, \ldots, F_{\gamma k}\}$ of $\Gamma_k$ has $\mathcal{C}_k$ as its
underlying set of directed cycles. Therefore,
\begin{equation}\label{Gamma_Gamma_k}
  \Gamma_k = \oplus_{i=1}^\gamma F_{ik}
  \quad\text{and}\quad
  \Gamma = \oplus_{k=1}^u \Gamma_k
\end{equation} 

For  $1\leq k\leq  u$ and $1\leq j\leq \omega$, considering that every cycle of $H_j$ has length $t\geq \lcm(\mathcal{L})$ and that $\lcm(\mathcal{L})$ is odd (since, by assumption, $L$ does not contain even integers), by Lemma \ref{stability_conditions} it follows that $H_j$ admits an $L_k$-stable map $\beta_{k,j}$ (over $H_j$). We claim that $\mathcal{G}=\{G_{ij}\mid i\in[1,\gamma], j\in [1,\omega]\}$ is the desired $2$-decomposition of $\Gamma \times \Omega$, where
\[
  G_{ij} = \bigsqcup_{k=1}^u G_{ijk}\quad\text{and}\quad 
  G_{ijk} = F_{ik} \times_{\beta_{k,j}} H_j.
\]

We first show that each $G_{ij}$ satisfies \ref{thm:cir1:1} and \ref{thm:cir1:2}. Indeed,
Theorem \ref{thm:2-regular}
guarantees that each $G_{ijk}$ is a
2-regular digraph 
whose components have length $t$.
Now, recalling that 
$\mathcal{C}_1, \ldots, \mathcal{C}_u$ is a partition of the underlying set $\mathcal{C}_\mathcal{D}$ of directed cycles of $\mathcal{D}$, it follows that the directed cycles composing each $F_i$ are partitioned between $F_{i1}, \ldots, F_{iu}$, hence
$\bigsqcup_{k=1}^u V(F_{ik}) =V(F_{i})$. 
Since each  
$V(G_{ijk}) = V(F_{ik})\times V(H_j)$, it follows that
$G_{ij1}, \ldots, G_{iju}$ are pairwise vertex disjoint,
for every 
$1\leq i\leq \gamma$ 
and 
$1\leq j\leq \omega$.
Hence
\[
V(G_{ij}) = \bigcup_{k=1}^u V(F_{i}(L_k))\times V(H_j) = 
V(F_i) \times V(H_j) = V(F_i) \times V(\Omega).\]

It is left to show that $\cal G$ decomposes $\Gamma \times \Omega$. This is equivalent to prove that 
\[
\mathcal{G}'=\{G_{ijk}\mid i\in[1,\gamma], j\in [1,\omega], k\in[1,u]\}
\] 
decomposes $\Gamma \times \Omega$. In view of Theorem \ref{thm:properties}, taking into account \eqref{Gamma_Gamma_k} and recalling that each $\Gamma_k$ is a symmetric digraph, we have that 
\[
\begin{aligned}\oplus_{i,j,k} A(G_{i,j,k}) 
&= \oplus_{j,k}
\oplus_{i=1}^\gamma\; F_{ik} \times_{\beta_{k,j}} H_j \\
&\hspace{-.6cm}\underset{\text{Thm \ref{thm:properties}.(1)}}{=} \oplus_{j,k}\;
\left(\oplus_{i=1}^\gamma\; F_{ik}\right) \times_{\beta_{k,j}} H_j \\
&\underset{\text{\eqref{Gamma_Gamma_k}}}{=} \oplus_{j,k}\; \Gamma_{k} \times_{\beta_{k,j}} H_j \\
&\hspace{-.6cm}\underset{\text{Thm \ref{thm:properties}.(3)}}{=} \oplus_{j,k}\; \Gamma_{k} \times H_j \\
&= \oplus_{j=1}^{\omega}\; (\oplus_{k=1}^u\; \Gamma_{k}) \times H_j\\
&\underset{\text{\eqref{Gamma_Gamma_k}}}{=} \oplus_{j=1}^{\omega}\; \Gamma \times H_j
=  \Gamma \times (\oplus_{j=1}^{\omega}\;  H_j)
= \Gamma \times \Omega.
\end{aligned}
\]
We have therefore proven that $\mathcal{G}'$ decomposes $\Gamma \times \Omega$, and this completes the proof.
\end{proof}

\subsection{$\vec{C}_t$-decomposition of $\vec{X}(t, \{0,\pm1, \pm2\} ) \times K^*_{2n}$}
\label{SS:spec}
It remains to be shown that $\vec{X}(t, \{0,\pm1, \pm2\} ) \times K^*_{2n}$ admits a $\vec{C}_t$-decomposition. To do so, we will prove a statement analogous to Theorem \ref{thm:cir1}. The construction given in Theorem \ref{prop:circ} is an adaptation of a construction given in the proof of Theorem 6 of \cite{ASSW} to the directed setting and thus, we omit certain details in the proof of Theorem \ref{prop:circ}.

\begin{theorem}
\label{prop:circ}
Let $L=\{\ell_1, \ldots, \ell_s\}$ be a set of odd integers greater than one and let $\mathcal{L}=[L_1, \ldots, L_u]$ be a non-empty multi-set of subsets of $L$. Furthermore, assume that $\Gamma$ has a  $2$-decomposition $\mathcal{D}$ symmetric relative to $\mathcal{L}$ with set of cycles $\mathcal{C}_{\mathcal{D}}=\{C_1, \ldots, C_r\}$. Then, for all odd $t\geqslant\max(5,\lcm(\mathcal{L}))$, the digraph $\vec{X}(t, \{0,\pm 1,\pm2\} ) \times \Gamma$ admits a $2$-decomposition $\mathcal{D}'=\{F_{ja}\mid 1\leq j\leq r, 1\leq a\leq 5\}$ into digraphs that satisfy the following properties:

\begin{enumerate}
\item$V(F_{ja})=\mathbb{Z}_t\times V(C_j)$, and
\item each $F_{ja}$ is the vertex-disjoint union of directed $t$-cycles.
\end{enumerate}
\end{theorem}

\begin{proof}

To simplify notation, we let $V(\vec{X}(t, \{0,\pm 1,\pm2\} ) \times \Gamma)=\{i_j \mid i \in \mathds{Z}_t \ \textrm{and} \ j \in V(\Gamma)\}$. 

First, we partition the vertices of $\vec{X}(t, \{0,\pm 1,\pm2\} ) \times \Gamma$ into sets defined as follows: for each $v \in V(\Gamma)$, we have $X_{v}=\{i_v \mid i=0,\ldots, t-1\}$. Let  $\mathcal{C}_{\mathcal{D}}$ be the set of directed cycles of $\mathcal{D}$. By hypothesis, there exists a partition of $\mathcal{C}_{\mathcal{D}}$, $Q=[Q_1, \ldots, Q_u]$, such that for $k \in \{1, \ldots, u\}$, the set $Q_k$ contains all directed cycles partitioning symmetric digraph $\Gamma_k$. Then, we let $M=M_k=\lcm(L_k)$. For each $k \in \{1, \ldots, u\}$, we now construct a $\vec{C}_t$-decomposition of $\vec{X}(t, \{0,\pm 1,\pm2\} ) \times \Gamma_k$. 

For each arc $(j_1, j_2)$ of $\Gamma_k$, we define five sets of arcs between $X_{j_1}$ and $X_{j_2}$. Note that addition is done modulo $t$:

\begin{align*}
&&B{(j_1, j_2)}=&
\begin{cases}
(i_{j_1}, (i-1)_{j_2}), \ \textrm{if $0\leqslant i \leqslant M$ or $i$ is odd;}\\
(i_{j_2}, (i-1)_{j_1}), \ \textrm{if $M+1\leqslant i \leqslant t-1$ and $i$ is even};\\
\end{cases}\\
&&C{(j_1, j_2)}=&
\begin{cases}
(i_{j_1}, (i+1)_{j_2}), \ \textrm{if $0\leqslant i \leqslant M-1$ or $i$ is even;}\\
(i_{j_2}, (i+1)_{j_1}), \ \textrm{if $M\leqslant i \leqslant t-1$ and $i$ is odd};\\
\end{cases} \\
&&D{(j_1, j_2)}=&
\begin{cases}
(i_{j_1}, i_{j_2}), \ \textrm{if $0\leqslant i \leqslant M-1$ or $i$ is even;}\\
(i_{j_2}, (i+2)_{j_1}), \ \textrm{if $M-1\leqslant i \leqslant t-3$ and $i$ is even};\\
\end{cases} \\
&&E{(j_1, j_2)}=&
\begin{cases}
(i_{j_1}, (i+2)_{j_2}), \ \textrm{if $0\leqslant i \leqslant M-2$, $i=t-1$, or $i$ is odd;}\\
(i_{j_2}, i_{j_1}), \ \textrm{if $M\leqslant i \leqslant t-1$ and $i$ is odd};\\
\end{cases} \\
&&F{(j_1, j_2)}=&
\begin{cases}
(i_{j_1}, (i-2)_{j_2}), \ \textrm{if $0\leqslant i \leqslant M$ or $i$ is odd;}\\
(i_{j_2}, (i-2)_{j_1}), \ \textrm{if $M+1\leqslant i \leqslant t-1$ and $i$ is even}.\\
\end{cases} 
\end{align*} 

\begin{figure} [htpb]
\begin{subfigure}{0.19\textwidth}
\centering
\begin{tikzpicture}[thick,  every node/.style={circle,draw=black,fill=black!90, inner sep=1.5}, scale=1]
 \node (x0) at (0.0, 0.0) [label=left:$0$, label=above:$j_1$] {};
\node(y0) at (1.0, 0.0) [label=above:$j_2$]{};
 \node (x1) at (0.0, -1.0) [label=left:$1$] {};
 \node (y1) at (1.0, -1.0) {};
 \node (x2) at (0.0, -2.0) [label=left:$2$] {};
 \node (y2) at (1.0, -2.0) {};
 \node (x3) at (0.0, -3.0) [label=left:$3$] {};
 \node (y3) at (1.0, -3.0) {};
 \node (x4) at (0.0, -4.0) [label=left:$4$] {};
 \node (y4) at (1.0, -4.0) {};
 \node (x5) at (0.0, -5.0) [label=left:$5$] {};
 \node (y5) at (1.0, -5.0) {};
 \node (x6) at (0.0, -6.0) [label=left:$6$] {};
 \node (y6) at (1.0, -6.0) {};
 \node (x7) at (0.0, -7.0) [label=left:$7$] {};
 \node (y7) at (1.0, -7.0) {};
 \node (x8) at (0.0, -8.0) [label=left:$8$] {};
 \node (y8) at (1.0, -8.0) {};
 \node (x9) at (0.0, -9.0) [label=left:$9$] {};
 \node (y9) at (1.0, -9.0) {};
 \node (x10) at (0.0, -10.0) [label=left:$10$] {};
 \node (y10) at (1.0, -10.0) {};
 \node (x11) at (0.0, -11.0) [label=left:$11$] {};
 \node (y11) at (1.0, -11.0) {};
 \node (x12) at (0.0, -12.0) [label=left:$12$] {};
 \node (y12) at (1.0, -12.0) {};
 \node (x13) at (0.0, -13.0) [label=left:$13$] {};
 \node (y13) at (1.0, -13.0) {};
 \node (x14) at (0.0, -14.0) [label=left:$14$] {};
 \node (y14) at (1.0, -14.0) {};
 \node (x15) at (0.0, -15.0) [label=left:$15$] {};
 \node (y15) at (1.0, -15.0) {};
 \node (x16) at (0.0, -16.0) [label=left:$16$] {};
 \node (y16) at (1.0, -16.0) {};
 \node (x17) at (0.0, -17.0) [label=left:$17$] {};
 \node (y17) at (1.0, -17.0) {};
 \node (x18) at (0.0, -18.0) [label=left:$18$] {};
 \node (y18) at (1.0, -18.0) {};
 \node (x19) at (0.0, -19.0) [draw=gray, fill=gray, label=left:$0$] {};
 \node (y19) at (1.0, -19.0) [draw=gray, fill=gray]{};
 \node (x20) at (0.0, -20.0) [draw=gray, fill=gray, label=left:$1$] {};
 \node (y20) at (1.0, -20.0) [draw=gray, fill=gray]{};
 
\path [very thick, draw=black, postaction={very thick, on each segment={mid arrow}}]
(x1) to (y0)
(x2) to (y1)
(x3) to (y2)
(x4) to (y3)
(x5) to (y4)
(x6) to (y5)
(x7) to (y6)
(x8) to (y7)
(x9) to (y8)
(x10) to (y9)
(x11) to (y10)
(x12) to (y11)
(x13) to (y12)
(x14) to (y13)
(x15) to (y14)
(y16) to (x15)
(x17) to (y16)
(y18) to (x17)
(x19) to (y18);

\end{tikzpicture}
\caption{Set $B(j_1,j_2)$.}
\end{subfigure}
\begin{subfigure}{0.19\textwidth}
\centering
\begin{tikzpicture}[thick,  every node/.style={circle,draw=black,fill=black!90, inner sep=1.5}, scale=1]
  \node (x0) at (0.0, 0.0) [label=left:$0$, label=above:$j_1$] {};
\node(y0) at (1.0, 0.0) [label=above:$j_2$]{};
 \node (x1) at (0.0, -1.0) [label=left:$1$] {};
 \node (y1) at (1.0, -1.0) {};
 \node (x2) at (0.0, -2.0) [label=left:$2$] {};
 \node (y2) at (1.0, -2.0) {};
 \node (x3) at (0.0, -3.0) [label=left:$3$] {};
 \node (y3) at (1.0, -3.0) {};
 \node (x4) at (0.0, -4.0) [label=left:$4$] {};
 \node (y4) at (1.0, -4.0) {};
 \node (x5) at (0.0, -5.0) [label=left:$5$] {};
 \node (y5) at (1.0, -5.0) {};
 \node (x6) at (0.0, -6.0) [label=left:$6$] {};
 \node (y6) at (1.0, -6.0) {};
 \node (x7) at (0.0, -7.0) [label=left:$7$] {};
 \node (y7) at (1.0, -7.0) {};
 \node (x8) at (0.0, -8.0) [label=left:$8$] {};
 \node (y8) at (1.0, -8.0) {};
 \node (x9) at (0.0, -9.0) [label=left:$9$] {};
 \node (y9) at (1.0, -9.0) {};
 \node (x10) at (0.0, -10.0) [label=left:$10$] {};
 \node (y10) at (1.0, -10.0) {};
 \node (x11) at (0.0, -11.0) [label=left:$11$] {};
 \node (y11) at (1.0, -11.0) {};
 \node (x12) at (0.0, -12.0) [label=left:$12$] {};
 \node (y12) at (1.0, -12.0) {};
 \node (x13) at (0.0, -13.0) [label=left:$13$] {};
 \node (y13) at (1.0, -13.0) {};
 \node (x14) at (0.0, -14.0) [label=left:$14$] {};
 \node (y14) at (1.0, -14.0) {};
 \node (x15) at (0.0, -15.0) [label=left:$15$] {};
 \node (y15) at (1.0, -15.0) {};
 \node (x16) at (0.0, -16.0) [label=left:$16$] {};
 \node (y16) at (1.0, -16.0) {};
 \node (x17) at (0.0, -17.0) [label=left:$17$] {};
 \node (y17) at (1.0, -17.0) {};
 \node (x18) at (0.0, -18.0) [label=left:$18$] {};
 \node (y18) at (1.0, -18.0) {};
 \node (x19) at (0.0, -19.0) [draw=gray, fill=gray, label=left:$0$] {};
 \node (y19) at (1.0, -19.0) [draw=gray, fill=gray]{};
 \node (x20) at (0.0, -20.0) [draw=gray, fill=gray, label=left:$1$] {};
 \node (y20) at (1.0, -20.0) [draw=gray, fill=gray]{};

\path [very thick, draw=black, postaction={very thick, on each segment={mid arrow}}]
	
(x0) to (y1)
(x1) to (y2)
(x2) to (y3)
(x3) to (y4)
(x4) to (y5)
(x5) to (y6)
(x6) to (y7)
(x7) to (y8)
(x8) to (y9)
(x9) to (y10)
(x10) to (y11)
(x11) to (y12)
(x12) to (y13)
(x13) to (y14)
(x14) to (y15)
(y15) to (x16)
(x16) to (y17)
(y17) to (x18)
(x18) to (y19);
	
\end{tikzpicture}
\caption{Set $C(j_1,j_2)$.}
\end{subfigure}
\begin{subfigure}{0.19\textwidth}
\centering
\begin{tikzpicture}[thick,  every node/.style={circle,draw=black,fill=black!90, inner sep=1.5}, scale=1]
 \node (x0) at (0.0, 0.0) [label=left:$0$, label=above:$j_1$] {};
\node(y0) at (1.0, 0.0) [label=above:$j_2$]{};
 \node (x1) at (0.0, -1.0) [label=left:$1$] {};
 \node (y1) at (1.0, -1.0) {};
 \node (x2) at (0.0, -2.0) [label=left:$2$] {};
 \node (y2) at (1.0, -2.0) {};
 \node (x3) at (0.0, -3.0) [label=left:$3$] {};
 \node (y3) at (1.0, -3.0) {};
 \node (x4) at (0.0, -4.0) [label=left:$4$] {};
 \node (y4) at (1.0, -4.0) {};
 \node (x5) at (0.0, -5.0) [label=left:$5$] {};
 \node (y5) at (1.0, -5.0) {};
 \node (x6) at (0.0, -6.0) [label=left:$6$] {};
 \node (y6) at (1.0, -6.0) {};
 \node (x7) at (0.0, -7.0) [label=left:$7$] {};
 \node (y7) at (1.0, -7.0) {};
 \node (x8) at (0.0, -8.0) [label=left:$8$] {};
 \node (y8) at (1.0, -8.0) {};
 \node (x9) at (0.0, -9.0) [label=left:$9$] {};
 \node (y9) at (1.0, -9.0) {};
 \node (x10) at (0.0, -10.0) [label=left:$10$] {};
 \node (y10) at (1.0, -10.0) {};
 \node (x11) at (0.0, -11.0) [label=left:$11$] {};
 \node (y11) at (1.0, -11.0) {};
 \node (x12) at (0.0, -12.0) [label=left:$12$] {};
 \node (y12) at (1.0, -12.0) {};
 \node (x13) at (0.0, -13.0) [label=left:$13$] {};
 \node (y13) at (1.0, -13.0) {};
 \node (x14) at (0.0, -14.0) [label=left:$14$] {};
 \node (y14) at (1.0, -14.0) {};
 \node (x15) at (0.0, -15.0) [label=left:$15$] {};
 \node (y15) at (1.0, -15.0) {};
 \node (x16) at (0.0, -16.0) [label=left:$16$] {};
 \node (y16) at (1.0, -16.0) {};
 \node (x17) at (0.0, -17.0) [label=left:$17$] {};
 \node (y17) at (1.0, -17.0) {};
 \node (x18) at (0.0, -18.0) [label=left:$18$] {};
 \node (y18) at (1.0, -18.0) {};
 \node (x19) at (0.0, -19.0) [draw=gray, fill=gray, label=left:$0$] {};
 \node (y19) at (1.0, -19.0) [draw=gray, fill=gray]{};
 \node (x20) at (0.0, -20.0) [draw=gray, fill=gray, label=left:$1$] {};
 \node (y20) at (1.0, -20.0) [draw=gray, fill=gray]{};

\path [very thick, draw=black, postaction={very thick, on each segment={mid arrow}}]
	
(x0) to (y0)
(x1) to (y1)
(x2) to (y2)
(x3) to (y3)
(x4) to (y4)
(x5) to (y5)
(x6) to (y6)
(x7) to (y7)
(x8) to (y8)
(x9) to (y9)
(x10) to (y10)
(x11) to (y11)
(x12) to (y12)
(x13) to (y13)
(x14) to (y14)
(y14) to (x16)
(x16) to (y16)
(y16) to (x18)
(x18) to (y18);
	
\end{tikzpicture}
\caption{Set $D(j_1,j_2)$.}
\end{subfigure}
\begin{subfigure}{0.19\textwidth}
\centering
\begin{tikzpicture}[thick,  every node/.style={circle,draw=black,fill=black!90, inner sep=1.5}, scale=1]
 \node (x0) at (0.0, 0.0) [label=left:$0$, label=above:$j_1$] {};
\node(y0) at (1.0, 0.0) [label=above:$j_2$]{};
 \node (x1) at (0.0, -1.0) [label=left:$1$] {};
 \node (y1) at (1.0, -1.0) {};
 \node (x2) at (0.0, -2.0) [label=left:$2$] {};
 \node (y2) at (1.0, -2.0) {};
 \node (x3) at (0.0, -3.0) [label=left:$3$] {};
 \node (y3) at (1.0, -3.0) {};
 \node (x4) at (0.0, -4.0) [label=left:$4$] {};
 \node (y4) at (1.0, -4.0) {};
 \node (x5) at (0.0, -5.0) [label=left:$5$] {};
 \node (y5) at (1.0, -5.0) {};
 \node (x6) at (0.0, -6.0) [label=left:$6$] {};
 \node (y6) at (1.0, -6.0) {};
 \node (x7) at (0.0, -7.0) [label=left:$7$] {};
 \node (y7) at (1.0, -7.0) {};
 \node (x8) at (0.0, -8.0) [label=left:$8$] {};
 \node (y8) at (1.0, -8.0) {};
 \node (x9) at (0.0, -9.0) [label=left:$9$] {};
 \node (y9) at (1.0, -9.0) {};
 \node (x10) at (0.0, -10.0) [label=left:$10$] {};
 \node (y10) at (1.0, -10.0) {};
 \node (x11) at (0.0, -11.0) [label=left:$11$] {};
 \node (y11) at (1.0, -11.0) {};
 \node (x12) at (0.0, -12.0) [label=left:$12$] {};
 \node (y12) at (1.0, -12.0) {};
 \node (x13) at (0.0, -13.0) [label=left:$13$] {};
 \node (y13) at (1.0, -13.0) {};
 \node (x14) at (0.0, -14.0) [label=left:$14$] {};
 \node (y14) at (1.0, -14.0) {};
 \node (x15) at (0.0, -15.0) [label=left:$15$] {};
 \node (y15) at (1.0, -15.0) {};
 \node (x16) at (0.0, -16.0) [label=left:$16$] {};
 \node (y16) at (1.0, -16.0) {};
 \node (x17) at (0.0, -17.0) [label=left:$17$] {};
 \node (y17) at (1.0, -17.0) {};
 \node (x18) at (0.0, -18.0) [label=left:$18$] {};
 \node (y18) at (1.0, -18.0) {};
 \node (x19) at (0.0, -19.0) [draw=gray, fill=gray, label=left:$0$] {};
 \node (y19) at (1.0, -19.0) [draw=gray, fill=gray]{};
 \node (x20) at (0.0, -20.0) [draw=gray, fill=gray, label=left:$1$] {};
 \node (y20) at (1.0, -20.0) [draw=gray, fill=gray]{};

\path [very thick, draw=black, postaction={very thick, on each segment={mid arrow}}]
	
(x0) to (y2)
(x1) to (y3)
(x2) to (y4)
(x3) to (y5)
(x4) to (y6)
(x5) to (y7)
(x6) to (y8)
(x7) to (y9)
(x8) to (y10)
(x9) to (y11)
(x10) to (y12)
(x11) to (y13)
(x12) to (y14)
(x13) to (y15)
(x15) to (y17)
(y15) to (x15)
(x17) to (y19)
(y17) to (x17)
(x18) to (y20);
	
\end{tikzpicture}
\caption{Set $E(j_1,j_2)$.}
\end{subfigure}
\begin{subfigure}{0.19\textwidth}
\centering
\begin{tikzpicture}[thick,  every node/.style={circle,draw=black,fill=black!90, inner sep=1.5, label distance=0 mm}, scale=1]
 \node (x0) at (0.0, 0.0) [label=left:$0$, label=above:$j_1$] {};
\node(y0) at (1.0, 0.0) [label=above:$j_2$]{};
 \node (x1) at (0.0, -1.0) [label=left:$1$] {};
 \node (y1) at (1.0, -1.0) {};
 \node (x2) at (0.0, -2.0) [label=left:$2$] {};
 \node (y2) at (1.0, -2.0) {};
 \node (x3) at (0.0, -3.0) [label=left:$3$] {};
 \node (y3) at (1.0, -3.0) {};
 \node (x4) at (0.0, -4.0) [label=left:$4$] {};
 \node (y4) at (1.0, -4.0) {};
 \node (x5) at (0.0, -5.0) [label=left:$5$] {};
 \node (y5) at (1.0, -5.0) {};
 \node (x6) at (0.0, -6.0) [label=left:$6$] {};
 \node (y6) at (1.0, -6.0) {};
 \node (x7) at (0.0, -7.0) [label=left:$7$] {};
 \node (y7) at (1.0, -7.0) {};
 \node (x8) at (0.0, -8.0) [label=left:$8$] {};
 \node (y8) at (1.0, -8.0) {};
 \node (x9) at (0.0, -9.0) [label=left:$9$] {};
 \node (y9) at (1.0, -9.0) {};
 \node (x10) at (0.0, -10.0) [label=left:$10$] {};
 \node (y10) at (1.0, -10.0) {};
 \node (x11) at (0.0, -11.0) [label=left:$11$] {};
 \node (y11) at (1.0, -11.0) {};
 \node (x12) at (0.0, -12.0) [label=left:$12$] {};
 \node (y12) at (1.0, -12.0) {};
 \node (x13) at (0.0, -13.0) [label=left:$13$] {};
 \node (y13) at (1.0, -13.0) {};
 \node (x14) at (0.0, -14.0) [label=left:$14$] {};
 \node (y14) at (1.0, -14.0) {};
 \node (x15) at (0.0, -15.0) [label=left:$15$] {};
 \node (y15) at (1.0, -15.0) {};
 \node (x16) at (0.0, -16.0) [label=left:$16$] {};
 \node (y16) at (1.0, -16.0) {};
 \node (x17) at (0.0, -17.0) [label=left:$17$] {};
 \node (y17) at (1.0, -17.0) {};
 \node (x18) at (0.0, -18.0) [label=left:$18$] {};
 \node (y18) at (1.0, -18.0) {};
 \node (x19) at (0.0, -19.0) [draw=gray, fill=gray, label=left:$0$] {};
 \node (y19) at (1.0, -19.0) [draw=gray, fill=gray]{};
 \node (x20) at (0.0, -20.0) [draw=gray, fill=gray, label=left:$1$] {};
 \node (y20) at (1.0, -20.0) [draw=gray, fill=gray]{};

\path [very thick, draw=black, postaction={very thick, on each segment={mid arrow}}]
(x2) to (y0)
(x3) to (y1)
(x4) to (y2)
(x5) to (y3)
(x6) to (y4)
(x7) to (y5)
(x8) to (y6)
(x9) to (y7)
(x10) to (y8)
(x11) to (y9)
(x12) to (y10)
(x13) to (y11)
(x14) to (y12)
(x15) to (y13)
(y16) to (x14)
(x17) to (y15)
(y18) to (x16)
(x19) to (y17)
(x20) to (y18);

\end{tikzpicture}
\caption{Set $F(j_1,j_2)$.}
\end{subfigure}
\caption{Illustrating the arcs of $\{B(j_1, j_2), C(j_1, j_2), D(j_1, j_2), E(j_1, j_2), F(j_1, j_2)\}$ in the proof of Theorem \ref{prop:circ} for $M=15$ and $t=19$.}
\label{fig:layers}
\end{figure}

\noindent Refer to Figure \ref{fig:layers} for an illustration of each set of arcs when $M=15$ and $t=19$. 

For each edge $\{j_1, j_2\} \in E(\Gamma'_k)$, where $\Gamma'_k$ is the underlying graph of $\Gamma_k$, we let \begin{multline*}
    S_{\{j_1, j_2\}}=\{B{(j_1, j_2)}, C{(j_1, j_2)},  D{(j_1, j_2)}, E{(j_1, j_2)}, F{(j_1, j_2)}\} \cup \\ \{B{(j_2, j_1)}, C{(j_2, j_1)}, D{(j_2, j_1)}, E{(j_2, j_1)}, F{(j_2, j_1)}\}.\end{multline*}

\noindent It is tedious but straightforward to verify that $S_{\{j_1, j_2\}}$ is a partition of the set of arcs with both endpoints in $X_{j_1} \cup X_{j_2}$. Consequently, the set  $\{ S_{\{j_1, j_2\}} \mid \{j_1, j_2\}\in E(\Gamma'_k)\}$ is a partition of the sets of arcs of $\vec{X}(t, \{0,\pm 1,\pm2\} ) \times \Gamma_k$. Lastly, since the set  $\{\Gamma_1, \ldots, \Gamma_u\}$ is a decomposition of $\Gamma$, then $\{ S_{\{j_1, j_2\}} \mid \{j_1, j_2\}\in E(\Gamma')\}$, where $\Gamma'$ is the underlying graph of $\Gamma$, is itself a partition of the arc set of $\vec{X}(t, \{0,\pm 1,\pm2\} ) \times \Gamma$.

For each directed cycle of $Q_k$, say $C_{k_q}=(v_1, v_2, \ldots, v_{\ell_q})$, where ${k_q}\in L_k$, we construct a set of five subdigraphs  of $\vec{X}(t, \{0,\pm 1,\pm2\} ) \times \Gamma$,  which we denote as $F_{k_q1}, F_{k_q2}, F_{k_q3}, F_{k_q4}, F_{k_q5}$, such that each subdigraph spans vertex set $X_{v_1} \cup X_{v_2} \cup \cdots \cup X_{v_{\ell_q}}$, and contains the following sets of arcs:

\begin{align*}
A(F_{k_q 1})&=C{(v_1, v_2)}\cup D{(v_2, v_3)} \cup E{(v_3, v_4)} \cup D{(v_4, v_5)} \cup\cdots \cup D{(v_{\ell_q-1}, v_{\ell_q})}\cup E{(v_{\ell_q}, v_1)};\\
A(F_{k_q 2})&=E{(v_1, v_2)}\cup C{(v_2, v_3)} \cup C{(v_3, v_4)} \cup \cdots \cup C{(v_{\ell_q-1}, v_{\ell_q})}\cup D{(v_{\ell_q}, v_1)};\\
A(F_{k_q 3})&=D{(v_1, v_2)}\cup E{(v_2, v_3)} \cup D{(v_3, v_4)} \cup E{(v_4, v_5)} \cup \cdots \cup E{(v_{\ell_q-1}, v_{\ell_q})}\cup C{(v_{\ell_q}, v_1)};\\
A(F_{k_q 4})&=B{(v_1, v_2)}\cup B{(v_2, v_3)} \cup B{(v_3, v_4)} \cup \cdots \cup B{(v_{\ell_q-1}, v_{\ell_q})}\cup B{(v_{\ell_q}, v_1)};\\
A(F_{k_q 5})&=F{(v_1, v_2)}\cup F{(v_2, v_3)} \cup F{(v_3, v_4)} \cup \cdots \cup F{(v_{\ell_q-1}, v_{\ell_q})}\cup F{(v_{\ell_q}, v_1)}.
\end{align*}

Again, it is tedious but straightforward to verify that each of the five subdigraphs constructed above is comprised of $\ell_q$ vertex-disjoint copies of $\vec{C}_t$ and thus has $t\ell_q$ vertices. Furthermore, for each edge $\{j_1, j_2\}$ of $\Gamma'_k$, each of $(j_1, j_2)$ and $(j_2, j_1)$ appears in exactly one directed cycle in $Q_k$. Thus, we get a 2-decomposition of $\vec{X}(t, \{0,\pm 1,\pm2\} ) \times \Gamma_k$ into $5|Q_k|$ 2-regular digraphs, each comprised of the disjoint union of $\vec{C}_t$. Clearly, we have that $V(F_{k_q j}))=\mathds{Z}_t \times V(C_{k_q})$. 

Since the set of symmetric subdigraphs of $\Gamma$, $\{\Gamma_1, \ldots, \Gamma_u\}$, associated with $Q$ is a decomposition of $\Gamma$, the set $\mathcal{D}'=\{F_{ja}\mid 1\leq j\leq r, 1\leq a\leq 5\}$ is in fact the desired 2-decomposition of $\vec{X}(t, \{0,\pm 1,\pm2\} ) \times \Gamma.$ \end{proof}

We point out that, when $\Gamma$ admits a directed 2-factorisation that is symmetric relative to $\mathcal{L}=\{\ell_1, \ldots, \ell_s\}$, then the $\vec{C}_t$-decomposition of $\vec{X}(t, \{0,\pm 1,\pm2\} ) \times \Gamma$ that arises from Theorem \ref{prop:circ} is in fact a $\vec{C}_t$-factorisation of $\vec{X}(t, \{0,\pm 1,\pm2\} ) \times \Gamma$.

\section{A solution of 
OP$^*(5^2, 3^s)$, with $s$ even
}
\label{S:sol}
To use Theorem \ref{thm:key} to build a $\vec{C}_t$-factorisation of $K_{2n[t]}^*$ for $t \geqslant 15$, we will construct a 2-factorisation of $K^*_{2n}$ that is symmetric relative to $\mathcal{L}=[\{3,5\}]$. To this end, it will suffice to construct a solution to OP$^*(5, 3^{s_1})$ and OP$^*(5^2, 3^{s_2})$ with $s_1$ being odd and $s_2$ being even.  Zhang and Du \cite[Theorem 1,3]{ZhangDu} established the existence of a solution to OP$^*(5, 3^{s_1})$ for every odd  $s_1\geq 0$. In this section, we prove an analogous result for OP$^*(5^2, 3^{s_2})$.

Theorem \ref{thm:Uniform} addresses the case  $s=0$, corresponding to OP$^*(5^2)$. As for the case $s=2$, a separate construction is also required.  We will use a solution of Quirion \cite{Qui} which is a $3$-rotational solution to OP$^*(5^2, 3^2)$. For completeness, we provide the set of three starters given in \cite{Qui}.

\begin{lemma} [Quirion \cite{Qui}]
\label{lem:16}
The digraph $K^*_{16}$ admits a 2-factorisation of type $[5^2, 3^2]$.
\end{lemma}
\begin{proof}
Let $V(K^*_{16})=\mathds{Z}_{15} \cup \{\infty\}$ and let $H=\langle 3\rangle$ be the subgroup of $\mathds{Z}_{15}$ of order $5$. We now construct three directed $2$-factors of type $[5^2, 3^2]$:
\begin{align*}
F_1=&[(8,11,13,\infty, 14), (6,9,7,10,12), (3,5,4), (0,1,2)];\\
F_2=&[(9,14,11,12,\infty), (2,10,3,13,7), (1,6,5), (0,4,8)];\\
F_3=&[(5,10,7,13,9), (2,6,12,4,11), (1,14,\infty), (0,8,3)].
\end{align*}

One can check that $\mathcal{F}=\{F_i + h\mid i\in\{1,2,3\},\; h\in H\}$ is 
a solution to OP$^*(5^2, 3^2)$ (where $F_i + h$ is the digraph obtained from $F_i$ by replacing each vertex $x\neq \infty$ with $x+h$) .
\end{proof}

To solve OP$^*(5^2, 3^4)$, we construct a $1$-rotational directed 2-factorisation of type $[5^2, 3^4]$ of $K^*_{22}$ over the unique non-abelian group $G$ of order 21, which can be defined in additive notation as follows:  $G=(\mathbb Z_3\times\mathbb Z_7,+)$, where the operation $+$ is defined by
\begin{equation}\label{21}
(i,j)+(\alpha,\beta)=(i+\alpha,4^\alpha j+\beta),
\end{equation}
with the first and second coordinates computed modulo $3$ and $7$, respectively. For a 1-rotational directed 2-factorisation, we require a non-abelian group because, in Section 9 of \cite{KadriSajna}, Kadri and \v{S}ajna show that $1$-rotational directed $2$-factorisations of $K^*_{2n}$ do not exist under the action of an abelian group of order $2n-1$. 

The 1-rotational solution to OP$^*(5^2, 3^4)$ given in Lemma \ref{lem:22} has the particularity that it is also symmetric relative to $\mathcal{L}=[\{3\}, \{5\}]$. This means that, if an arc appears in a directed 3-cycle, then the arc going in the opposite direction also appears in a 3-cycle; likewise for directed 5-cycles.

\begin{lemma}
\label{lem:22}
The digraph $K^*_{22}$ admits a 2-factorisation of type $[5^2, 3^4]$ that is symmetric  relative to
$\mathcal{L}=[\{3\},\{5\}]$.
\end{lemma}
\begin{proof}
Let $V(K^*_{22})=G\,\cup\,\{\infty\}$, where $G$ is the
unique non-abelian group of order $21$ defined by \eqref{21}.
Consider the directed $2$-factor, $F=C_1\cup C_2\cup C_3\cup C_4\cup C_5 \cup C_6$, where:
\begin{align*}
&
C_1=\big((0,4),(1,1),(0,1),(0,0),\infty\big), && C_2=\big((0,2),(0,3),(2,6),(0,6),(2,5)\big),\\
&C_3=\big((0,5),(2,3),(2,0)\big),
&&C_4=\big((1,0),(2,4),(1,5)\big), \\
&C_5=\big((1,4),(2,2),(1,6)\big),&& C_6=\big((1,2),(2,1),(1,3)\big)
\end{align*}
One can check that $\mathcal{F}=\{F+g\mid g\in G\}$
is a solution to OP$^*(5^2,3^4)$, where $F+g$ is the
directed $2$-factor obtained from $F$ by replacing
every vertex $x\neq\infty$ with $x+g$.

Furthermore, the oriented differences $b-a$ of the arcs
$(a,b)$ belonging to the two directed $5$-cycles
$C_1$ and $C_2$ of $F$, with $a\neq \infty \neq b$,
are precisely the elements of
\begin{equation}\label{lem:22:eq}
\begin{aligned}
S
&=\{
(1,4),(2,0),(0,6),(0,1),
(2,3),(1,0),(2,6),(1,2)
\}\\
&=\{\pm(1,4),\pm(2,0),\pm(0,6),\pm(2,3)\}.
\end{aligned}
\end{equation}

\noindent Since these differences are pairwise distinct, the set
\[
\mathcal{C}
=\{C_1+g\mid g\in G\}
\cup\{C_2+g\mid g\in G\}
\]
forms a decomposition of the digraph 
$\Gamma = \vec{X}(G,S)\oplus \{(\infty,g),(g,\infty)\mid g\in G\}$, where $\vec{X}(G,S)$ is the directed Cayley graph on vertex-set $G$ with arc set $\{(a,b) \mid b-a\in S\}$.
By \eqref{lem:22:eq}, $S=-S$, hence $\Gamma$
is a symmetric digraph. Therefore, $\mathcal{C}$
decomposes the symmetric digraph $\Gamma$ into directed $5$-cycles.
On the other hand, the set $\mathcal{C}'$ consisting
of all right translates of the directed $3$-cycles
in $F$ decomposes the symmetric digraph
$K_{22}^*\setminus\Gamma$.
Consequently, $\mathcal{F}$ is a solution to
OP$^*(5^2,3^4)$ that is symmetric relative to
$\mathcal{L}=[\{3\},\{5\}]$.
\end{proof}

We now prove the main result of this section, Theorem~\ref{thm:OP35}. Our approach is inspired by the methods of Zhang and Du~\cite{ZhangDu} and uses an adaptation of Stinson’s Filling in the Hole construction. One of the key ingredients of the proof of Theorem \ref{thm:OP35} are  directed cycle frames. Cycle frames were initially studied by Stinson in \cite{Stinson} and are of particular interest to researchers as they can be used to construct solutions to instances of the Oberwolfach problem as done in \cite{ASSW}.

To define a directed cycle frame,  we require the following definitions. Let $\{G_1, \ldots, G_u\}$ denote the set of holes of $K^*_{[g_1, \ldots, g_u]}$ with $|G_i|=g_i$.  A \emph{holey $\vec{C}_t$-factor missing group $G_i$} of $\Gamma=K^*_{[g_1, \ldots, g_u]}$ is a 2-regular subdigraph of $\Gamma$ which contains all vertices of $\Gamma$ except for those coming from the group $G_i$. A \emph{directed $t$-cycle frame of type $[g_1, \ldots, g_u]$}, denoted $t$-DCF($g_1, \ldots, g_u)$, is a decomposition of $K^*_{[g_1, \ldots, g_u]}$ into holey $C_t$-factors. We now make the following key remark regarding directed $t$-cycle frame. 

\begin{rem} 
\label{rem:balanced}
Let  $\mathcal{F}$ be a $t$-DCF$(g_1,\ldots,g_u)$. Then $\mathcal{F}$ contains exactly $g_i$ holey-factors that miss the group of size $g_i$. Indeed, let $\mathcal{F}=\{F_{ij}\mid 1\leq i\leq u, 1\leq j\leq a_{i}\}$ where each $F_{ij}$ is a holey-factor missing the group $G_i$ of size $g_i$. Letting $g=g_1+\cdots+g_u$, it follows that
\[ \textstyle
\sum_{i=1}^u a_i(g-g_i) = 
|A(K^*_{[g_1,\ldots,g_u]})| = 
\sum_{i=1}^u g_i(g-g_i).
\]
Considering that the out-degree of every vertex $x\in G_i$ is $g-g_i$, there must be exactly $g-g_i$ holey factors of $\mathcal{F}$ containing $x$, and then $G_i$. Therefore, letting $a=a_1+\cdots+a_u$ and recalling that each $a_i$ counts the number of holey-factors in $\mathcal{F}$ missing $G_i$, we have that
\[a-a_i = g-g_i,\quad\text{hence}\quad
a_i = a-g+g_i,
\]
for $1\leq i\leq u$.
Substituting this expression of $a_i$ in the previous equality yields $(a-g)\sum_{i=1}^u (g-g_i)=0$, hence $a=g$, and therefore each $a_i=g_i$.
\end{rem}

We recall that when $[g_1^{e_1}, \ldots, g_s^{e_s}]=[g^{u}]$, we write $K_{u[g]}^*$ in place of $K_{[g^u]}$, and use $t$-DCF$(g^u)$ to denote the corresponding directed cycle frame.  A $3$-DCF($g^u$) is also known as a \emph{Mendelsohn frame}. Existence of $3$-DCF($m^n)$ is almost completely resolved by Bennett al. \cite{BenWei}. 

\begin{theorem}\cite{BenWei}
\label{3-DCF}
A $3$-DCF($g^u$) exists if and only if $g(u-1)\equiv 0 \pmod{3}$ with possible exceptions for $u=6$ and $g \in \{3,21\}$. 
\end{theorem}

We will now use Theorem \ref{3-DCF} to obtain a solution to OP$^*(5^2, 3^s)$.

\begin{theorem} 
\label{thm:OP35}
Let $s_1,s_2\geqslant 0$ with $s_1$ odd and $s_2$ even. The digraph $K^*_{2n}$ admits a directed 2-factorisation of type $[5, 3^{s_1}]$ when 
$2n=5+3s_1\equiv 2\pmod{3}$, and of type $[5^2, 3^{s_2}]$ when $2n=10+3s_2 \equiv 1\pmod{3}$.
\end{theorem}

\begin{proof}
By \cite[Theorem 1.3]{ZhangDu}, there exists a solution to OP$^*(5, 3^{s_1})$ for all odd $s_1\geqslant 1$. 

The cases in which $s_2 \in \{0,2,4\}$ follow from Theorem \ref{thm:Uniform}, and Lemmas \ref{lem:16} and \ref{lem:22}. Therefore, we assume that $s_2\geq 6$ and thus, that $2n= 10+3s_2\geq 28$.  

Write $2n=6k+4$, with $k=\frac{s_2}{2}+1 \geqslant 4$, and let $V(K^*_{2n})=\left(\cup_{i=1}^k G_i\right) \cup W  $ where 
$G_i=\{i_1, i_2, i_3, i_4, i_5, i_6\}$ and $W=\{x, y, w, z\}$. Given  $S\subseteq V(K^*_{2n})$, we denote by $K_S^*$ the complete symmetric digraph with vertex set $S$.

By Theorem \ref{thm:Uniform}, there exists a $\vec{C}_5$-factorisation $\mathcal{H}=\{H_1, H_2, \ldots, H_{9}\}$ of $K^*_{W\,\cup\,G_1}$. Furthermore, by Theorem  \ref{3-DCF}, there exists a $3$-DCF($6^k$), say  $X= \{X_{j_i} \mid 
1\leq i\leq k,  1\leq j\leq 6\}$, whose set of groups is $\{G_1, \ldots, G_k\}$ and where $\{X_{j_i} \mid  1\leq j\leq 6\}$ is the set of holey $\vec{C}_3$-factors of $X$ missing $G_i$, for every $1\leq i\leq k$.

For each $i \in \{2,3, \ldots, k\}$, we construct the following three $\vec{C}_3$-factors of $K^*_{G_{i}}$:
\begin{align*}
Y_{1_i}&=[(i_1,i_2,i_4), (i_3,i_5,i_6)];& Y_{2_i}&=[(i_2,i_3,i_6), (i_1,i_4,i_5)]; & Y_{3_i}&=[(i_3,i_1,i_5), (i_2,i_6,i_4)].
\end{align*}
\noindent Let $\Gamma_i$ be the digraph obtained by removing the arcs of $Y_{1_i}, Y_{2_i},$ and $Y_{3_i}$ from $K^*_{G_i}$.
For each $j \in \{1,2,3\}$, let $Y_j= \bigcup_{i=2}^k Y_{j_i} $. Notice that each $Y_j$ is a $\vec{C}_3$-factor of $K^*_{S}$, where $S=V(K^*_{2n})\setminus  (G_1\,\cup\, W)$.

Finally, we denote by $K^*_{W, G_i} $ the complete bipartite digraph whose parts are $W$ and $G_i$. For each $i \in \{2,3,\ldots, k\}$, we consider the
$\vec{C}_5$-factorisation $\mathcal{P}$ of $K^*_{W, G_i}\,\cup\, \Gamma_i $ comprised of the following
six $\vec{C}_5$-factors:

\begin{align*}
P_{1_i}&=[(i_6, x, i_3, i_4, y), (i_1, z, i_5, w, i_2)]; &P_{4_i}=[(y, i_3, x, i_5, i_2), (i_1, i_6, z, i_4, w)];\\ 
P_{2_i}&=[(i_2, i_5, y, i_1, x), (i_3, z, i_6, w, i_4)]; &P_{5_i}= [(i_4, i_6, y, i_5, x), (i_1, w, i_3, i_2, z)];\\ 
P_{3_i}&=[(x, i_6, i_1, y, i_2), (i_3, w, i_5, i_4, z)]; & P_{6_i}=[(i_3, y, i_4, x, i_1), (i_2, w, i_6, i_5, z)].
\end{align*}

Now, by suitably joining the ``partial'' factors constructed above, we build the desired $2$-factorisation of $K^*_{2n}$. The first nine directed 2-factors of $K^*_{2n}$  of type $[5^2, 3^{s_2}]$ are constructed as follows: 
\[\mathcal{F}_1=\{H_j\, \cup\, Y_j \mid 1\leq j\leq 3\}\cup \{H_j\, \cup\, X_{{(j-3)}_1} \mid 4\leq j\leq 9\}.\]
Also, for each 
$2\leq i\leq k$, let 
\[\mathcal{F}_i=\{P_{j_i}\,\cup\, X_{j_i} \mid 1\leq j\leq 6\}.\]

We claim that $\mathcal{F}=\mathcal{F}_1\, \cup\, \mathcal{F}_2\, \cup\, \cdots \,\cup\, \mathcal{F}_k$ is the desired 2-factorisation. Indeed,
since $X$ is a $3$-DCF($6^k$), each arc between two groups is used by exactly one directed $2$-factor. Furthermore, since $\mathcal{H}$ is a $\vec{C}_5$-factorisation of $K^*_{G_1\,\cup\, W}$, every arc with both end points in $G_1\,\cup\, W$ is used exactly once (this includes arcs with both endpoints in $W$). Lastly, for each $2\leq i\leq k$,  it can be verified that $\{Y_{i_j} \mid 1\leq j\leq 3\} \cup \{P_{i_j} \mid 1\leq j\leq 6\}$ uses all arcs with both endpoints in $G_i$ and all arcs with exactly one endpoint in $G_i$ and one endpoint in $W$. Thus, $\mathcal{F}$ is the desired directed 2-factorisation of $K^*_{2n}$. 
\end{proof}

In Section \ref{S:proof}, we will jointly use Theorem \ref{thm:key} and \ref{thm:OP35} to prove Theorem \ref{thm:mainours} for $t\geqslant 15$. To address the remaining cases, we take a different  approach which requires particular constructions described in the next section.

\section{Directed cycle frames}
\label{S:DCF}

As demonstrated in the previous section, directed cycles frames can be used to construct solutions to instances of the OP$^*$. In the literature, directed cycle frames have been considered for directed cycles of length three with groups of uniform sizes as done in \cite{BenWei}. In this section, we initiate the study of directed cycle frames for directed cycles of length $t\geqslant 4$. For our purpose, we will assume that $t$ is odd and $t \geqslant 5$. In Theorems \ref{thm:frame^4} and \ref{thm:frame^5}, stated below, we establish the existence of a $t$-DCF$(t^u)$ for every odd $t\geq 5$ and $u\in \{4,5\}$. Then, in Theorem \ref{thm:DCF}, we will use a generalization of the methods of \cite{Wang}, which use certain group divisible designs, to construct a $t$-DCF$([(st)^4, \ell t])$. In Section \ref{S:proof}, we then use the directed cycle frames constructed in this section to obtain $\vec{C}_t$-factorisation of $K^*_{2n[t]}$.

\begin{theorem} \label{thm:frame^4}
For every odd $t\geq 5$, there exists a $t$-DCF$(t^4)$.
\end{theorem}

\begin{proof} We start with a $\vec{C}_3$-decomposition of $K_4^*$, namely $\{(1,2,3),(0,3,2),(0,1,3),(0,2,1)\}$. Applying Theorem \ref{thm:key}, with $L=[\{3\}]$,  we obtain a $2$-decomposition $\mathcal{D}$ of $K^*_{4[t]}$ whose $2$-regular digraphs have vertex set equal to $(V(K_4^*)\setminus\{x\}) \times \Z_t$, for some $x \in V(K_4^*)$, and each digraph is comprised of vertex disjoint directed $t$-cycles. Thus, each $2$-regular digraph in $\mathcal{D}$ is  a holey $\vec{C}_t$-factor of $K^*_{4[t]}$ missing the group corresponding to $x$. Hence, $\mathcal{D}$ is a $t$-DCF$(t^4)$.
\end{proof}

In contrast to Theorem~\ref{thm:frame^4}, the remaining two results rely on difference methods and an approach based on group divisible designs, as explained below. Our next result, Theorem \ref{thm:frame^5}, relies on Lemma \ref{lem:frame_starter} stated below which provides us with a general method for constructing directed cycle frames. We omit its proof, as it is a straightforward adaptation of the proof of the corresponding undirected result in \cite[Lemma~2.1]{BCDT}. 

For the statement of Lemma \ref{lem:frame_starter}, we will require the following definitions. First, we note that in Sections \ref{S:intro} and \ref{S:prod}, $\Gamma$ denoted a graph. In this section, we view $K^*_{u[g]}$ as a Cayley digraph and use $\Gamma$ to denote its underlying group, rather than a graph. More precisely, we denote by $\vec{X}(\Gamma, S)$, with $S\subseteq \Gamma\setminus\{0\}$, the \emph{Cayley digraph} with vertex set $\Gamma$ and arc set $\{(x,y)\mid y-x\in S\}$; clearly, when $\Gamma$ is cyclic, we obtain a circulant digraph. The \emph{list of differences of a subdigraph of $\vec{X}(\Gamma, S)$} is the multi-set $\Delta F=\{y-x \mid (x,y)\in A(F)\}$. It is not too difficult to see that  $K^*_{u[g]}=\vec{X}(\Gamma, \Gamma \setminus G)$ where $\Gamma$ is a group of order $gu$ and $G$ is a subgroup of $\Gamma$ of order $g$. Lemma \ref{lem:frame_starter} shows that, to construct a $t$-DCF($[g^u]$), it suffices to construct a single holey $\vec{C}_t$-factor of  $K^*_{u[g]}$ whose list of differences is $\Gamma\setminus G$.

\begin{lemma}\label{lem:frame_starter}
  Let $\Gamma$ be a group of order $gu$ and let $G$ be a subgroup of $\Gamma$ of order $g$. Furthermore, let $F$ be the vertex-disjoint union of $\frac{g(u-1)}{t}$ directed $t$-cycles such that
  \[
    V(F) = \Gamma\setminus G= \Delta F.
  \]
Then, $\{F+\gamma \mid \gamma\in \Gamma\}$ is a $t$-DCF$(g^u)$. 
\end{lemma}

We now establish the existence of a $t$-DCF$(t^5)$ for every odd $t\geq 3$. Our result is obtained by suitably orienting the cycles of an undirected $t$-cycle frame of $2K_{5[t]}$, with $2K_{5[t]}$ being the graph $K_{5[t]}$ with each edge repeated twice,  whose construction is stated without proof in \cite[Theorem~9.1]{BCDT}.

\begin{theorem}\label{thm:frame^5}
For every odd $t\geq 3$, there exists a $t$-DCF$(t^5)$.
\end{theorem}

\begin{proof}
Let $\Gamma = \Z_5 \times \Z_t$ with subgroup $G=\{0\}\times \Z_t$. 
In our construction we exploit the ring structure of $\Gamma$ with componentwise multiplication. For subsets $S_1, S_2\subset \Gamma$, we define $S_1\cdot S_2=\{(x_1x_2, y_1y_2)\mid (x_1,y_1)\in S_1, (x_2,y_2)\in S_2\}$; when $S_1=\{(x,y)\}$, we simply write $(x,y) \cdot S_2$.

We construct two directed $t$-cycles $A_{1}=(a_{0}, a_{1}, \ldots, a_{t-1})$ and $A_{-1}=(a_{t-1}, a_{t-2}, \ldots, a_0)$ such that:
  \[
    a_{0}=(3,0)
    \quad\text{and}\quad
    a_{j}=
    \begin{cases}
      (1, - j) & \text{if $j$ is odd},\\
      (2, j)  & \text{if $j\neq0$ is even}.      
    \end{cases}
  \]
Let $(b_1, b_2, b_3, b_4) = \big(1,-1,-1,1\big)$. For each $i \in \{1,2,3,4\}$, let $B_i = (i,b_i) A_{b_i}$, where $B_i$ is the directed $t$-cycle obtained by replacing every vertex $(x,y)$ of $A_{b_i}$ with 
$(i,b_i)\cdot(x,y)=(ix, b_iy)$.

To prove the assertion, it is enough to show  that $F=\{B_1, B_2, B_3, B_4\}$ satisfies the hypothesis of Lemma \ref{lem:frame_starter} with $(g,u) = (t,5)$. That is, we will now show that

\[V(F) = \Gamma\setminus G = \Delta F.
\]
Since $F$ consists of four directed $t$-cycles and $V(F)=\Gamma\setminus G$ has cardinality $4t$, it will then follow that $F$ is a holey $\vec{C}_t$-factor.

We first show that $V(F) = \Gamma\setminus G$.
Since $V(A_{1}) = V(A_{-1}) =  \{(3,0)\}\,\cup\, \left(\{1,2\}\times Y\right)$, where
$Y=\{2,4,6, \ldots, t-1\}\subset \Z_{t}$,
it follows that, for each $i\in \{1,2,3,4\}$, we have
\[
V(B_i) = (i,b_i)\cdot V(A_1) = 
\{(3i,0)\}\,\cup\, \left(\{i,2i\}\times b_iY\right).
\]
Note that, since $t$ is odd,  $-Y = \{1,3, \ldots, t-2\}$. Therefore,
\[
\begin{aligned}
  W=V(B_1\,\cup\, B_4) &= \{(2,0), (3,0)\} \,\cup\, \{1,2,3,4\}\times Y;\\
  W'=V(B_2\,\cup\, B_3) &= \{(1,0), (4,0)\} \,\cup\, \{1,2,3,4\}\times -Y.  
\end{aligned}
\]

\noindent Observe that  $Y\,\cup\, -Y = \Z_t\setminus\{0\}$. Thus
\[V(F) = W\,\cup\, W' = (\Z_{5}\setminus\{0\})\times \Z_t = \Gamma\setminus G.
\]

It remains to show that $\Delta F=\Gamma\setminus G$. Since
$\Delta B_i=
(i,b_i)\cdot\Delta A_{b_i}$, we have
$\Delta F=\bigcup_{i=1}^4 (i,b_i)\cdot \Delta A_{b_i}$.
Furthermore, since the arcs of $A_{-1}$ are directed in the opposite direction of those of $A_{1}$, it follows that  $\Delta A_{-1}=-\Delta A_{1}$.
Consequently,
\[
(i,-1)\cdot\Delta A_{-1}=(-i,1)\cdot\Delta A_{1},
\]
and hence 
$\Delta F=\Delta A_{1}\cdot\big\{(1,1),(-2,1),(-3,1),(4,1)\big\}$.

A direct computation gives

\begin{multline*}
\Delta A_1=\{(3,-1),(-s,0),(1,1)\}\;\cup\;    
\big\{\{1\}\times
\{\pm3,\pm7,\ldots,\pm(t-3+s)\}\big\} \;\cup\; \\ 
\big\{\{-1\}\times
 \{\pm5,\pm9,\ldots,\pm(t-3-s)\}\big\}.
\end{multline*}

\noindent where  $s=1$ if $t \equiv 1 \pmod{4}$, and $s=-1$ if $t \equiv 3 \pmod{4}$.
The second coordinates of the elements of $\Delta A_1$
run through all the elements of $\Z_t$ exactly once with all first
coordinates being nonzero. Moreover, $\{1,-2,-3,4\}=\Z_5\setminus\{0\}$ and
multiplication by any nonzero element permutes
$\Z_5\setminus\{0\}$. It follows that
\[
\Delta F = \Delta A_1\cdot\big\{(1,1),(-2,1),(-3,1),(4,1)\big\} = (\Z_5\setminus\{0\})\times\Z_t
=\Gamma\setminus G,
\]
thus completing the proof.
\end{proof}

The final result of this section, Theorem \ref{thm:DCF}, uses the same approach based on group
divisible designs as that used in \cite{BenWei}.

We first recall some preliminary definitions and facts about group divisible designs. Let $K$ be a set of positive integers greater than one, and let $[g_1, \ldots, g_\alpha]$ be a multi-set of positive integers.  A $K$-group-divisible design of type $[g_1, \ldots, g_\alpha]$, denoted $K$-GDD($[g_1, \ldots, g_\alpha]$)  is a triple $(X,\mathcal G,\mathcal B)$ in which $\mathcal G$ is a partition of point set $X$ into $
\alpha$ sets, which we call \emph{groups}), of order $g_1, \ldots, g_\alpha$, respectively. Every block in $\mathcal B$ contains $k\in K$ points, and every pair of points from distinct groups occurs in exactly one block. 
Therefore, no block contains two points from the same group. A transversal design $\operatorname{TD}(k,g)$ is a $\{k\}$-GDD of type $[g^k]$. In a $\operatorname{TD}(k,g)$, each block meets every group in exactly one point. Thus, there are precisely $g^2$ blocks.

The existence of a $\operatorname{TD}(k,s)$ is equivalent to the existence of $k-2$ mutually orthogonal Latin squares (MOLS($s$)) of order $s$~\cite{AbelColbournDinitz2007}. In Theorem \ref{thm:DCF}, we will require three MOLS($s$). These are known to exists for all $s \geqslant 4$ with a definite exception for $s=6$ and a possible exception for $s=10$~\cite{AbelColbournDinitz2007}.

Transversal designs are often used to construct cycle frames, as done in \cite{Stinson}. They can also be used to construct directed cycle frames, as done in \cite[Lemma 3.6]{BenWei}, to prove the following theorem.

\begin{theorem} \cite{BenWei}
\label{thm:frame_non_uniform}
If $s\not\in\{2, 3, 6, 10\}$ and $0 \leq \ell \leq s$, then there exists a $3$-DCF$((3s)^4, (3\ell )^1)$.
\end{theorem}

In Theorem \ref{thm:DCF}, we generalise the methods of \cite{BenWei} to construct a $t$-DCF$([(st)^4, \ell t])$ and a $t$-DCF$([((s-1)t)^4, s t^1])$, where $s,\ell \in \mathbb{N}$ and $0\leqslant \ell \leqslant s$. The key ingredient is a TD$(5,s)$ from which we will strategically remove $s-\ell$ points from a single group to obtain a $\{4,5\}$-GDD of type $[s^4, \ell]$. As for the second case, we will remove four points from the same block to obtain a $\{4,5\}$-GDD of type $[s, (s-1)^4]$. 
We then obtain a $\{K^*_4, K^*_5\}$-decomposition of $K^*_{[s^4, l]}$ in the first case, while in the latter case, we have a $\{K^*_4, K^*_5\}$-decomposition of $K^*_{[(s-1)^4, s]}$. In both decompositions, each $K^*_4$ and $K^*_5$ corresponds to a block of the corresponding GDD and each group of the GDD corresponds to an independent set. 

\begin{theorem}\label{thm:DCF}
If $s\not\in\{2, 3, 6, 10\}$, $0 \leq \ell \leq s$ and $t\geq 5$ is odd, then there exist a $t$-DCF$((st)^4, \ell t)$  and a $t$-DCF$(st, ((s-1)t)^4)$.
\end{theorem}

\begin{proof} Let $s$ be a positive integer with $s\not\in\{2, 3, 6, 10\}$, and let $0 \leq \ell \leq s$ and $t\geq 5$ be odd.
By removing $s-\ell$ points from one group of a TD$(5,s)$ we obtain a $\{4,5\}$-GDD of type $[s^4,\ell]$. Similarly, given any block $B$ in a TD$(5,s)$, by removing any four points of $B$ yields a $\{4,5\}$-GDD of type $[s, (s-1)^4]$. In both cases, we denote the set of points 
of these GDDs
by $X$, the set of groups  by $\{G_1, \ldots, G_5\}$, and the corresponding set of blocks by  $\mathcal{B}$. It is not too difficult to see that each GDD corresponds to a decompositions of  $K^*_{[s^4,\, \ell]}$ and $K^*_{[s,\, (s-1)^4]}$ into copies of $K^*_4$ and $K^*_5$, with each copy of $K^*_4$ and $K^*_5$ corresponding to a block of order four of five, respectively.

Next, we blow up every point of these two GDDs by $t$ to get a decomposition $\mathcal{B}[t]= 
\{B[t]\mid B\in \mathcal{B}\}$ of the complete multipartite digraph $K^*_{\mathcal{G}}$ with vertex set $X\times \{1,\ldots, t\}$, where 
\begin{enumerate} 
  \item the groups of $K_{\mathcal{G}}$ are
  $G'_u = G_u\times \{1,\ldots, t\}$, for $u\in \{1,2,3,4,5\}$,
  \item $\mathcal{G}=[(st)^4, \ell t]$ or
$\mathcal{G}=[ st, ((s-1)t)^4]$,  and 
  \item $V(B[t])=V(B)\times \{1,\ldots, t\}$ for each $B \in \mathcal{B}$.
\end{enumerate}
Each digraph $B[t]$, with $B\in \mathcal{B}$, is isomorphic to  $K^*_{4[t]}$ or $K^*_{5[t]}$. By virtue of Theorems \ref{thm:frame^4} and \ref{thm:frame^5}, we can fill $B[t]$ with a $t$-DCF$(t^\alpha)$, say $\mathcal{F}^B$, where 
$\alpha=|B|\in\{4,5\}$. More precisely, for each $B\in\mathcal{B}$, let
\[
\mathcal{F}^B=\{F_{x,j}^B \mid x\in B \ \textrm{and}\ j \in \{1,\ldots, t\} \}
\] 
where $F_{x,j}^B$ is the holey $\vec{C}_t$-factor missing $\{x\}\times \{1,\ldots,t\}$, that is,
$V(F_{x,j}^B)= (B\setminus\{x\})\times \{1,\ldots,t\}$.
It follows that $\mathcal{F}=\bigcup_{B\in\mathcal{B}} \mathcal{F}^B$ is a decomposition of $K_\mathcal{G}$.
 
For every $i\in X$,  $j\in \{1,\ldots,t\}$ and $B\in \mathcal{B}$, let 
\[
\overline{F}^B_{ij}
=
\begin{cases} 
  F^B_{ij} & \text{if $i\in B$},\\
  \varnothing  & \text{otherwise}
\end{cases}
 \]
Notice that $\overline{F}^B_{ij}$ and $\overline{F}^{B'}_{ij}$  
are pairwise edge-disjoint whenever $B\neq B'$; also,
$\overline{F}_{ij} = \oplus_{B\in\mathcal{B}} \overline{F}^B_{ij}$  is a $2$-regular digraph of $K_\mathcal{G}$ such that
\begin{enumerate} 
  \item its components have length $t$, and
  \item $V(\overline{F}_{ij})= V(\mathcal{G}\setminus G'_u)$, where $G'_u$ is the group containing $\{i\}\times \{1,\ldots, t\}$.
\end{enumerate}
In other words, $\overline{F}_{ij}$ is a holey $\vec{C}_t$-factor of $K_\mathcal{G}$ missing the group $G'_u$ containing all points in $\{i\}\times \{1,\ldots, t\}$.
Therefore, 
$\overline{\mathcal{F}} = 
\{\overline{F}_{ij}\mid 
i\in X, 
j\in \{1,\ldots,t\}
\}$ 
is the desired 
$t$-DCF$(\mathcal{G})$, and this completes the proof.
\end{proof}

We end this section by showing  that we can combine a $t$-DCFs with a $\vec{C}_t$-factorisations of small complete equipartite symmetric digraphs to construct larger $\vec{C}_t$-factorisations of the same type of digraphs.

\begin{lemma} \label{DCF+F=FF}
If there exists a  $t$-DCF$(g_1t,\ldots, g_ut)$ and a  $\vec{C}_t$-factorisation of $K^*_{(g_i+1)[t]}$, for every $1\leq i\leq u$, then there exists a $\vec{C}_t$-factorisation of $K^*_{g[t]}$, where $g=g_1+\cdots+g_u+1.$
\end{lemma}

\begin{proof}
Let $X=G_1\sqcup\cdots\sqcup G_u$, with $|G_i|=g_it$, and let $\mathcal{F}=\{F_i^j\mid 1\leq i\leq u,\ 1\leq j\leq g_it\}$ be a $t$-DCF$(g_1t,\ldots,g_ut)$, whose groups are $G_1, \ldots G_u$. Thus, for every $1\leq i\leq u$ and $1\leq j\leq g_it$, we have that  $V(F_i^j)=X\setminus G_i$. By Remark \ref{rem:balanced}, a group of order $g_it$ is missed by exactly $g_it$ holey $\vec{C}_t$-factors.

Let $I=\{\infty_1,\ldots,\infty_t\}$ be a set disjoint from $X$. For every $1\leq i\leq u$, consider a partition $\{G_i^1,\ldots, G_i^{g_i}\}$  of $G_i$ into $g_i$ sets of size $t$. We regard $G_i^1,\ldots,G_i^{g_i}$, and $I$  as the independent sets of $K^*_{(g_i+1)[t]}$. By assumption, each $K^*_{(g_i+1)[t]}$ admits a $\vec{C}_t$-factorisation which we denote as $\mathcal{H}_i = \{H_i^j\mid 1\leq j\leq g_it\}$. Observe that $\mathcal{H}_i$ contains exactly $g_it$ $\vec{C}_t$-factors.

For every $1\leq i\leq u$ and $1\leq j\leq g_it$, the factors $F_i^j$ and $H_i^j$ have disjoint vertex sets whose union is $X\,\cup\, I$. Hence $F_i^j \,\sqcup\, H_i^j$ is a $\vec{C}_t$-factor of $K^*_{g[t]}$. It is not difficult to check that  $\{F_i^j \,\sqcup\, H_i^j\mid
1\leq i\leq u, 
j\in 1\leq j\leq g_it\}$
is a $\vec{C}_t$-factorisation of $K^*_{g[t]}$.
\end{proof}

\section{Proof of the main result}
\label{S:proof}
We now have all the required tools to prove  the main result of this paper: Theorem 
\ref{thm:mainours}.  We first prove Theorem \ref{thm:main:1/2}, which settles the cases of Theorem~\ref{thm:mainours} corresponding to sufficiently large values of $t$.

\begin{theorem} \label{thm:main:1/2}
Let $n\geq 5$ and $t\geqslant 5$ be odd. The digraph $K^*_{2n[t]}$ admits a $\vec{C}_t$-factorisation if 
\[t\geq 
\begin{cases}
  p & \text{and $n\equiv 0\pmod{p}$ with $p\geq 3$ being odd},\\
  15 & \text{and $n\equiv 1,2 \pmod{3}$}, \textrm{or}\\
    5 & \text{and $n=11$}.\\
\end{cases}.
\]
\end{theorem}

\begin{proof} We will first assume that $n \neq 11$ and that $n\equiv 0\pmod{p}$ and that $p\geq 3$ is odd; hence $n=\alpha p$ for $\alpha\geq 1$. By Theorem \ref{thm:Uniform}, there exists a $\vec{C}_p$-factorisation of $K^*_{2\alpha p}$. This $\vec{C}_p$-factorisation is necessarily symmetric relative to $\mathcal{L}=[\{p\}]$. Theorem \ref{thm:key} then yields a $\vec{C}_t$-factorisation of $K^*_{2n[t]}$ when $t\geqslant \lcm(\mathcal{L})=p$.

Next, consider the case $n\equiv 1,2 \pmod{3}$. By Theorem \ref{thm:OP35}, there exists a $2$-factorisation of $K^*_{2n}$ that is
symmetric relative to $\mathcal{L}= [\{3,5\}]$. Consequently, Theorem \ref{thm:key} implies the existence of a $\vec{C}_t$-factorisation of $K^*_{2n[t]}$ when $t\geqslant \lcm(\mathcal{L})=\lcm(3,5)=15$. 

Lastly, if $n=11$, Lemma \ref{lem:22} establishes  the existence 
of a 2-factorisation of $K^*_{22}$ of type $[5^2, 3^4]$ that is symmetric  relative to
$\mathcal{L}=[\{3\},\{5\}]$. Therefore, Theorem \ref{thm:key} implies the existence of a $\vec{C}_t$-factorisation of $K^*_{22[t]}$ when $t\geqslant \lcm(\mathcal{L})=\max\{\lcm(3), \lcm(5)\}=5$, thus completing the proof.
\end{proof}

We now settle the cases of Theorem~\ref{thm:mainours} corresponding to sufficiently large values of $n$. More precisely, in Theorem \ref{thm:main:2/2} stated below, we construct a $\vec{C}_t$-factorisation of $K^*_{2n[t]}$ for all $n\geq 10$, with $n\not\in \{14,15, 24,25\}$, and all odd $t\geqslant 5$.

\begin{theorem}\label{thm:main:2/2}
  Let $n\geq 10$, with $n\neq 14,15, 24,25$, and let $t\geq 5$ be odd. The digraph $K^*_{2n[t]}$ admits a $\vec{C}_t$-factorisation.
\end{theorem}
\begin{proof} 
Let $\mathcal{S}=\{4,5,7,8,9\}\;\cup\;\{s\in \mathbb{N}\mid s\geq 12\;\text{is even}\}$ and set $\mathcal{N} = \{\frac{4s+\ell+1}{2}\mid \ell\leq s\in \mathcal{S},\; \ell\in\{3,5,7,9\}\}$. It is not difficult to check that
\[
 \mathcal{N} = \{n\in \mathbb{N} \mid n \geq 10,\; n\neq 11,14,15,24,25\}.
\]
Letting $n\in \mathcal{N}$ and $t\geq 5$ odd, we now build a $\vec{C}_t$-factorisation of $K^*_{2n[t]}$. Let $2n=4s+\ell+1$, with $\ell\leq s$, $s\in \mathcal{S}$ and $\ell \in \{3,5,7,9\}$. By Theorem \ref{thm:DCF}, there exists a $t$-DCF$((st)^4, \ell t)$. Furthermore, there exists a 
$\vec{C}_t$-factorisation of $K^*_{(s+1)[t]}$ and $K^*_{(\ell+1)[t]}$ in view of one or both of the following results:
\begin{enumerate} 
  \item Theorem \ref{thm:FranSaj} when $\ell,s \neq 9$, or
  \item Theorem \ref{thm:main:1/2} when $\ell=9$ or $s=9$.
\end{enumerate}
We then apply Lemma \ref{DCF+F=FF} (with $u=5, g_1=\cdots= g_4=s$, and $g_5=\ell$) to obtain a $\vec{C}_t$-factorisation of $K^*_{2n[t]}$.

Lastly, if $n=11$, we must construct a $\vec{C}_t$-factorisation of $K^*_{22[t]}$. 
By Theorem \ref{thm:DCF} (with $s=5$),  there exists a $t$-DCF$((4t)^4, 5 t)$. Also, by Theorem \ref{thm:FranSaj}, there exists a $\vec{C}_t$-factorisations of $K^*_{5[t]}$ and $K^*_{6[t]}$. As before,  Lemma \ref{DCF+F=FF}  (with  $u=5, g_1=\cdots= g_4=s-1$, and $g_5=s$) yields a $\vec{C}_t$-factorisation of $K^*_{22[t]}$.
\end{proof}

We conclude this paper with the proof of Theorem \ref{thm:mainours}, which is restated here for convenience. We point out that, although our methods cover most cases, they cannot be applied to the case $n=8$ when $t \leqslant 13$ and the pair $ (n,t)=(14,5)$. However, since $n$ is even and gcd$(2n,t)=1$ in all cases, Theorem \ref{thm:FranSaj}(3) applies to both cases, thus completing the proof of Theorem \ref{thm:mainours}.

\mainours*
\begin{proof}
In Table \ref{tab:cases}, for each admissible value of $(n,t)\neq (7,5)$,  we give the result that settles the corresponding case. 

    \begin{table}[htpb!]
    \centering
    \begin{tabular}{|c|c |c|} 
    \hline
    $t$ & $n$ & Authority \\ \hline
        $t\geqslant 15$ & $n\geqslant 5$ & Theorem \ref{thm:main:1/2}  \\ \hline 
          $t\geqslant 5$ &$n\in \{5,6,9,10, 11,15, 24, 25\}$ & Theorem \ref{thm:main:1/2} \\ \hline 
         $t\geqslant 5$ & $n\geqslant 10,\; n\not\in \{11,14, 15,24, 25\}$ & Theorem \ref{thm:main:2/2}  \\ \hline
        $t\geq 7$ & $n=7, 14$ & Theorem \ref{thm:main:1/2}  with $p=7$ \\ \hline 
        
         $t \geqslant 15$ & $8$ & Theorem  \ref{thm:main:1/2}  \\ \hline         
        
              $t=5$ & $14$ & Theorem \ref{thm:FranSaj}(3)\\ \hline 
         $t \in \{5,7,9,11,13\}$ & $8$ & Theorem \ref{thm:FranSaj}(3)\\ \hline 
        
    \end{tabular}
\caption{Listing all cases except $(n,t)=(7,5)$ of the proof of Theorem \ref{thm:mainours}.}
\label{tab:cases}
\end{table}

For the last case, $(n,t)= (7,5)$, a $\vec{C}_5$-factorisation $K^*_{14[5]}$, is constructed as follows. Let $H=\{0,13,26,39,52\}$ be the subgroup of order five of $\mathds{Z}_{65}$. Let $V(K^*_{14[5]})=\mathbb{Z}_{65}\cup \{\infty_1, \ldots, \infty_5\}$ such that the cosets of $H$ and the set $\{\infty_1, \ldots, \infty_5\}$ are the independent sets of $K^*_{14[5]}$. Consider the following 14 directed $5$-cycles 
\begin{align*}
&C_1=(1, 9, 49, 20, 42),&& C_2= (64, 56,16,45, 23),\\  
&C_3=(2, 8, 50, 19, 39),&& C_4=(63,57,15,46, 26),\\ 
&C_5=(3, 7, 51, 18, 21),&& C_6=(62, 58, 14, 47,44),\\ 
&C_7=(4, 6, 52, 17, 55),&& C_8=(61, 59, 13, 48, 10),\\
&C_9=(0, 11, 27, 12, 60),&&  C_{10}=(54, 38, 53, 5, \infty_1),\\ 
&C_{11}=(33, 24, 34, 22, \infty_2),&& C_{12}=(32, 41, 31, 43, \infty_3),\\ 
&C_{13}=(36, 37, 30, 25, \infty_4),&& C_{14}=(40, 29, 28, 35, \infty_5),
\end{align*} 
and let $F=\vec{C}_1\cup\cdots \cup \vec{C}_{14}$. One can check that $F$ is a $\vec{C}_5$-factor of $K^*_{14[5]}$ and that $\mathcal{F}=\{F+i\mid i\in \Z_{65}\}$
is the desired $\vec{C}_5$-factorisation of $K^*_{14[5]}$, where $F+i$ is the
directed $2$-factor obtained from $F$ by replacing
every vertex $x\in \Z_{65}$ with $x+i$, and leaving each $\infty_i$ fixed.
\end{proof}

We point out that Theorem \ref{thm:main:2/2} (which relies on the technique developed in Section 4) addresses most of the cases in Theorem \ref{thm:mainours}. For most of the remaining cases, we apply Theorem \ref{thm:main:1/2} which relies on blowing up 
particular solutions of OP$^*(5^r, 3^{s})$ using the methods in Section 3. Since these constructions are simpler than those in Section 4, we present Section 3 first, as we believe it is of general interest to provide simpler solutions when possible.

\section{Acknowledgements}

\noindent A.\ Lacaze-Masmonteil acknowledges the Pacific Institute for the Mathematical Sciences and Centre National de la Recherche Scientifique Postdoctoral Fellowship.   T. Traetta gratefully acknowledges support from GNSAGA of Istituto Nazionale di Alta Matematica. The research was also supported by the Italian Ministry of University and Research through the project named “Fondi per attività a carattere internazionale 2024".

\section{Declaration of generative AI use}
The authors chose the research direction and developed the mathematical ideas and proofs themselves. When revising the manuscript, they used Claude Opus 5.5 to help verify the content and clarify the exposition. No AI tool suggested a research direction or an alternative proof. The authors reviewed the feedback and take full responsibility for the manuscript.

\end{document}